\documentclass[final,a4paper]{amsart}
\usepackage{amssymb}
\usepackage{amsaddr}
\usepackage[utf8]{inputenc}
\usepackage[T1]{fontenc}
\usepackage[english]{babel}
\usepackage{mathtools}
\usepackage{csquotes}
\usepackage{comment}
\usepackage{xargs}
\usepackage{graphicx, xcolor}
\setkeys{Gin}{draft=false}
\usepackage[figurewithin=none]{caption,subcaption} 
\graphicspath{{./img/}} \usepackage{enumitem}
\setlist[enumerate,1]{label={(\roman*)}}
\usepackage{caption,subcaption}

\usepackage[pagewise,modulo,mathlines]{lineno}

\usepackage{hyperref}
\hypersetup{
  hidelinks,
  colorlinks  = true,    urlcolor    = blue,    linkcolor   = blue,    citecolor   = blue,      pdfauthor   = { },pdfsubject  = {Maniplexes},pdftitle    = {},  }

\usepackage[capitalise,noabbrev, nameinlink,]{cleveref}
\usepackage{tikz-cd}
\tikzcdset{row sep=tiny,arrows={shorten=-4pt}
}

\usepackage[loadshadowlibrary,shadow, colorinlistoftodos,textsize=tiny,obeyFinal]{todonotes}

\setuptodonotes{fancyline, backgroundcolor=gray!10,bordercolor=gray}

\makeatletter
\newcommand{\rhos}[1]{\ensuremath{\@rhos#1\@nil}}
\def\@rhos#1#2\@nil{\rho_{#1}\ifx\relax#2\relax\else \@rhos#2\@nil \fi }
\makeatother

\newcommandx{\inline}[2][1=]{\todo[inline, #1]{#2}}
\newcounter{hw}
\newcommandx{\homework}[2][1=]{\todo[inline, caption={Homework \thehw} #1]{\stepcounter{hw} #2}}

\newcommandx{\gabeLong}[2][1=Long todo, usedefault]{\todo[inline, color=green!25, caption={\textbf{Gabe:} #1}]{\textbf{Gabe: #1}. #2}}
\newcommandx{\micaelLong}[2][1=Long todo, usedefault]{\todo[inline, color=red!25,caption={\textbf{Micael:} #1}]{\textbf{Micael: #1}. #2}}
\newcommandx{\teroLong}[2][1=Long todo, usedefault]{\todo[inline,color=blue!25, caption={\textbf{Tero:} #1}]{\textbf{Tero: #1}. #2} }
\newcommandx{\primozLong}[2][1=Long todo, usedefault]{\todo[inline,color=blue!25, caption={\textbf{Primož:} #1}]{\textbf{Primož: #1}. #2} }
\newcommandx{\eliasLong}[2][1=Long todo, usedefault]{\todo[inline,color=yellow!25, caption={\textbf{Elías:} #1}]{\textbf{Elías: #1}. #2} }

\makeatletter
  \providecommand\@dotsep{5}
\makeatother

\theoremstyle{plain}
\newtheorem{thm}{Theorem}[section]
\newtheorem{theorem}[thm]{Theorem}

\newtheorem{lemma}[thm]{Lemma}

\newtheorem{proposition}[thm]{Proposition}

\newtheorem{corollary}[thm]{Corollary}

\newtheorem*{conjecture*}{Conjecture}

\theoremstyle{definition}

\newtheorem{definition}[thm]{Definition}

\newtheorem{example}[thm]{Example}

\theoremstyle{remark}

\newtheorem{remark}[thm]{Remark}
\newtheorem{problem}{Problem}

\numberwithin{equation}{section}

\Crefname{thm}{Theorem}{Theorems}
\Crefname{theorem}{Theorem}{Theorems}
\Crefname{lem}{Lemma}{Lemmas}
\Crefname{lemma}{Lemma}{Lemmas}
\Crefname{prop}{Proposition}{Propositions}
\Crefname{proposition}{Proposition}{Propositions}
\Crefname{coro}{Corollary}{Corollaries}
\Crefname{corollary}{Corollary}{Corollaries}
\Crefname{defn}{Definition}{Definitions}
\Crefname{definition}{Definition}{Definitions}
\Crefname{exam}{Example}{Examples}
\Crefname{eg}{Example}{Examples}
\Crefname{example}{Example}{Examples}
\Crefname{note}{Note}{Notes}
\Crefname{rem}{Remak}{Remarks}
\Crefname{remark}{Remak}{Remarks}

\usepackage{xargs}

\renewcommand{\leq}{\leqslant} \renewcommand{\geq}{\geqslant}
\renewcommand{\epsilon}{\varepsilon}   
\renewcommand{\{}{\lbrace}
\renewcommand{\}}{\rbrace}

\newcommand{\s}{\sigma}
\newcommand{\G}{\Gamma}

\newcommand{\cF}{\mathcal{F}}

\newcommand{\cK}{\mathcal{K}}
\newcommand{\cM}{\mathcal{M}}
\newcommand{\cN}{\mathcal{N}}
\newcommand{\cP}{\mathcal{P}}
\newcommand{\cQ}{\mathcal{Q}}

\DeclareMathOperator{\lcm}{lcm}
\DeclareMathOperator{\mon}{Conn} \DeclareMathOperator{\aut}{Aut}

\DeclareMathOperator{\Pos}{Pos}
\DeclareMathOperator{\GPR}{\mathcal{G}}
\DeclareMathOperator{\fl}{Fl}

\DeclareMathOperator{\con}{Conn}
\newcommand{\Conn}{\con}

\newcommand{\mix}{\diamondsuit}
\newcommand{\comix}{\mathbin{\square}}

\DeclareMathOperator{\ch}{X}

\DeclarePairedDelimiter{\gen}{\langle}{\rangle}

\newcommandx{\dtwoSM}[2][1=\cM, 2=s] {\hat{2}#2^{#1 - 1}}

\newcommandx{\gpr}[2][1=\cK, 2=s]{\GPR_{#2}(#1)}
\newcommand{\baseFlag}{\Phi_{0}}
\newcommandx{\Proot}[2][1=\cP, 2= \baseFlag, usedefault]{\left( #1,#2 \right)}

\usepackage[sorting=nyt, backend=bibtex, style=numeric,defernumbers=true,url=false,eprint=false,giveninits=true,
maxbibnames=9,isbn=false,sortcites = true,citestyle=numeric-comp,
]{biblatex}
\usepackage{tikz}
\usetikzlibrary{calc}

\definecolor{TangoButter}{HTML}{EDD400}
\definecolor{TangoOrange}{HTML}{F57900}
\definecolor{TangoChocolate}{HTML}{C17D11}
\definecolor{TangoChameleon}{HTML}{73D216}
\definecolor{TangoSkyBlue}{HTML}{2a98fb}\definecolor{TangoPlum}{HTML}{a660e8}\definecolor{TangoScarletRed}{HTML}{CC0000}
\definecolor{TangoAluminium}{HTML}{2E3436}

\NewDocumentCommand{\lensPlex}{mmO{0}}{\def\parP{#1}\def\parC{#2}\def\rot{#3}\def\apexY{2.5}\def\ra{2.6}\def\rb{0.9}\def\apexWt{0.30}\pgfmathsetmacro{\Del}{360/\parP} \pgfmathsetmacro{\ratio}{sin(\Del)/tan(\Del/4)-cos(\Del)}\pgfmathsetmacro{\wB}{(1-\apexWt)/(1+\ratio)}\pgfmathsetmacro{\wA}{\ratio*\wB}\pgfmathsetmacro{\fR}{sqrt((\wA+\wB*cos(\Del))^2+(\wB*sin(\Del))^2)}\pgfmathsetmacro{\Xamp}{\ra*\fR}\pgfmathsetmacro{\Yamp}{\rb*\fR}\pgfmathsetmacro{\Yc}{\apexWt*\apexY}\begin{tikzpicture}[line join=round, >=stealth, scale=1.2]
\coordinate (Top) at (0,\apexY);
    \coordinate (Bot) at (0,-\apexY);
\foreach \k in {1,...,\parP}{\pgfmathsetmacro{\ang}{-90+\Del*(\k-1)+\rot}\coordinate (P\k) at ({\ra*cos(\ang)},{\rb*sin(\ang)});}
\pgfmathsetmacro{\tmp}{cos(-90+\rot)}\xdef\Vright{1}\xdef\Vleft{1}\global\let\cmax\tmp\global\let\cmin\tmp
    \foreach \k in {2,...,\parP}{\pgfmathsetmacro{\ck}{cos(-90+\Del*(\k-1)+\rot)}\pgfmathtruncatemacro{\isgt}{\ck>\cmax}\ifnum\isgt=1 \xdef\Vright{\k}\global\let\cmax\ck\fi
      \pgfmathtruncatemacro{\islt}{\ck<\cmin}\ifnum\islt=1 \xdef\Vleft{\k}\global\let\cmin\ck\fi
    }
\begin{scope}[opacity=0.4]
\foreach \k in {1,...,\parP}{\pgfmathtruncatemacro{\kn}{mod(\k,\parP)+1}\pgfmathsetmacro{\sk}{sin(-90+\Del*(\k-1)+\rot)}\pgfmathsetmacro{\skn}{sin(-90+\Del*(\kn-1)+\rot)}\pgfmathtruncatemacro{\edash}{(\sk>0)*(\skn>0)}\pgfmathtruncatemacro{\adash}{(\sk>0)*(1-(\k==\Vright))*(1-(\k==\Vleft))}\ifnum\edash=1 \draw[dashed,gray,line width=1pt,dash pattern=on 5pt off 3pt] (P\k)--(P\kn);\fi
      \ifnum\adash=1
        \draw[dashed,gray,line width=1pt,dash pattern=on 5pt off 3pt] (Top)--(P\k);
        \draw[dashed,gray,line width=1pt,dash pattern=on 5pt off 3pt] (Bot)--(P\k);
      \fi
    }
\foreach \k in {1,...,\parP}{\pgfmathtruncatemacro{\kn}{mod(\k,\parP)+1}\pgfmathsetmacro{\sk}{sin(-90+\Del*(\k-1)+\rot)}\pgfmathsetmacro{\skn}{sin(-90+\Del*(\kn-1)+\rot)}\pgfmathtruncatemacro{\edash}{(\sk>0)*(\skn>0)}\pgfmathtruncatemacro{\adash}{(\sk>0)*(1-(\k==\Vright))*(1-(\k==\Vleft))}\ifnum\edash=0 \draw[gray,line width=1.3pt] (P\k)--(P\kn);\fi
      \ifnum\adash=0
        \draw[gray,line width=1.3pt] (Top)--(P\k);
        \draw[gray,line width=1.3pt] (Bot)--(P\k);
      \fi
    }
    \end{scope}
\foreach \i in {1,...,\parP}{\pgfmathtruncatemacro{\inext}{mod(\i,\parP)+1}\coordinate (Q\i A) at (barycentric cs:Top=\apexWt,P\i=\wA,P\inext=\wB);\coordinate (Q\i B) at (barycentric cs:Top=\apexWt,P\i=\wB,P\inext=\wA);}
\foreach \i in {1,...,\parP}{\pgfmathtruncatemacro{\inext}{mod(\i,\parP)+1}\coordinate (R\i A) at (barycentric cs:Bot=\apexWt,P\i=\wA,P\inext=\wB);\coordinate (R\i B) at (barycentric cs:Bot=\apexWt,P\i=\wB,P\inext=\wA);}
\foreach \i in {1,...,\parP}{\pgfmathtruncatemacro{\inext}{mod(\i,\parP)+1}\pgfmathsetmacro{\betai}{-90+\Del*(\i-1)+\rot}\draw[TangoSkyBlue, line width=1.6pt] (Q\i A) -- (Q\i B);
      \draw[TangoSkyBlue, line width=1.6pt] (R\i A) -- (R\i B);
\draw[TangoScarletRed, line width=1.6pt] (Q\i A) -- (R\i A);
      \draw[TangoScarletRed, line width=1.6pt] (Q\i B) -- (R\i B);
\draw[TangoChameleon, line width=1.6pt] (Q\i B) -- (Q\inext A);
      \draw[TangoChameleon, line width=1.6pt] (R\i B) -- (R\inext A);
\draw[TangoPlum, line width=1.6pt]
        plot[domain=0:1, samples=40, variable=\s]
          ({\Xamp*cos(\betai+3*\Del/4+\Del*\parC*\s)},
           {\Yc-2*\Yc*\s+\Yamp*sin(\betai+3*\Del/4+\Del*\parC*\s)});
      \draw[TangoPlum, line width=1.6pt]
        plot[domain=0:1, samples=40, variable=\s]
          ({\Xamp*cos(\betai+\Del/4+\Del*\parC*\s)},
           {\Yc-2*\Yc*\s+\Yamp*sin(\betai+\Del/4+\Del*\parC*\s)});
    }
\foreach \i in {1,...,\parP}{\fill[TangoAluminium] (Q\i A) circle (2.4pt);\fill[TangoAluminium] (Q\i B) circle (2.4pt);\fill[TangoAluminium] (R\i A) circle (2.4pt);\fill[TangoAluminium] (R\i B) circle (2.4pt);}
\pgfmathsetmacro{\legY}{\apexY+0.6}\foreach \lab/\col [count=\j from 0] in
        {0/TangoSkyBlue, 1/TangoChameleon, 2/TangoScarletRed, 3/TangoPlum}{\pgfmathsetmacro{\lx}{-2.45+\j*1.3}\node[anchor=base west, font=\small] at (\lx,\legY) {\lab:};\draw[\col, line width=1.6pt] ({\lx+0.4},{\legY+0.06}) -- ({\lx+1.05},{\legY+0.06});}
  \end{tikzpicture}}

\NewDocumentCommand{\lensPlexFlat}{mmO{0}}{\def\parP{#1}\def\parC{#2}\def\rot{#3}\pgfmathsetmacro{\Del}{360/\parP}\def\Rout{3}\def\Rin{1.6}\begin{tikzpicture}[line join=round, >=stealth, scale=1]
\foreach \i in {1,...,\parP}{\pgfmathsetmacro{\aA}{-90+\Del*(\i-1)+\rot+\Del/4}\pgfmathsetmacro{\aB}{-90+\Del*(\i-1)+\rot+3*\Del/4}\coordinate (Q\i A) at ({\Rout*cos(\aA)},{\Rout*sin(\aA)});\coordinate (Q\i B) at ({\Rout*cos(\aB)},{\Rout*sin(\aB)});\coordinate (R\i A) at ({\Rin*cos(\aA)},{\Rin*sin(\aA)});\coordinate (R\i B) at ({\Rin*cos(\aB)},{\Rin*sin(\aB)});}
\foreach \i in {1,...,\parP}{\pgfmathtruncatemacro{\inext}{mod(\i,\parP)+1}\pgfmathtruncatemacro{\ic}{mod(\i+\parC-1,\parP)+1}\pgfmathsetmacro{\aA}{-90+\Del*(\i-1)+\rot+\Del/4}\pgfmathsetmacro{\aB}{-90+\Del*(\i-1)+\rot+3*\Del/4}\draw[TangoSkyBlue, line width=1.6pt] (Q\i A) -- (Q\i B);
      \draw[TangoSkyBlue, line width=1.6pt] (R\i A) -- (R\i B);
\draw[TangoScarletRed, line width=1.6pt] (Q\i A) -- (R\i A);
      \draw[TangoScarletRed, line width=1.6pt] (Q\i B) -- (R\i B);
\draw[TangoChameleon, line width=1.6pt] (Q\i B) -- (Q\inext A);
      \draw[TangoChameleon, line width=1.6pt] (R\i B) -- (R\inext A);
\draw[TangoPlum, line width=1.6pt]
        plot[domain=0:1, samples=40, variable=\s]
          ({(\Rout+(\Rin-\Rout)*\s)*cos(\aA+\Del*\parC*\s)},
           {(\Rout+(\Rin-\Rout)*\s)*sin(\aA+\Del*\parC*\s)});
      \draw[TangoPlum, line width=1.6pt]
        plot[domain=0:1, samples=40, variable=\s]
          ({(\Rout+(\Rin-\Rout)*\s)*cos(\aB+\Del*\parC*\s)},
           {(\Rout+(\Rin-\Rout)*\s)*sin(\aB+\Del*\parC*\s)});
    }
\foreach \i in {1,...,\parP}{\fill[TangoAluminium] (Q\i A) circle (2.4pt);\fill[TangoAluminium] (Q\i B) circle (2.4pt);\fill[TangoAluminium] (R\i A) circle (2.4pt);\fill[TangoAluminium] (R\i B) circle (2.4pt);}
\pgfmathsetmacro{\legY}{\Rout+0.6}\foreach \lab/\col [count=\j from 0] in
        {0/TangoSkyBlue, 1/TangoChameleon, 2/TangoScarletRed, 3/TangoPlum}{\pgfmathsetmacro{\lx}{-2.45+\j*1.3}\node[anchor=base west, font=\small] at (\lx,\legY) {\lab:};\draw[\col, line width=1.6pt] ({\lx+0.4},{\legY+0.06}) -- ({\lx+1.05},{\legY+0.06});}
  \end{tikzpicture}}

\begin{document}

\title{Unfaithful rotary 4-maniplexes}
\begin{abstract}
We show that every unfaithful chiral 4-maniplex either has one facet or vertex, or its automorphism group has a normal cyclic subgroup of a particular kind.
Similarly, every unfaithful regular 4-maniplex either has one facet or vertex, has a normal cyclic subgroup, or satisfies one of three possible additional relations. For each of these possibilities, we exhibit several concrete families.
\end{abstract}

\author{Gabe Cunningham $^1$}
\address{$^1$Wentworth Institute of Technology, 02115  Boston MA, USA}

\author{Elías Mochán $^2$}

\author{Antonio Montero $^2$ $^3$}
\author{Primo\v{z} Poto\v{c}nik $^2$ $^3$}
\author{Micael Toledo $^2$ $^3$}
\address{$^2$Faculty of Mathematics and Physics, University of Ljubljana, 1000 Ljubljana, Slovenia}
\address{$^3$
Institute of Mathematics Physics and Mechanics, 1000 Ljubljana, Slovenia}

\email{cunninghamg1@wit.edu, jaime.mochan@im.unam.mx, antonio.montero@fmf.uni-lj.si}
\email{primoz.potocnik@fmf.uni-lj.si, micaelalexitoledo@gmail.com}

\maketitle

\listoftodos\relax

\section{Introduction}

Maniplexes are edge-colored graphs that generalize the flag graphs of maps on surfaces as well as the flag graphs of abstract polytopes. Specifically, an $n$-maniplex is an $n$-regular connected simple graph whose edges are colored using $\{0, \ldots, n-1\}$ such that every vertex is incident to an edge of each color, and such that the subgraph induced by the edges of colors $i$ and $j$ is a union of $4$-cycles whenever $|i-j| \geq 2$. We call the vertices of a maniplex \emph{flags}. Though the studies of maps on surfaces and abstract polytopes are both well-developed, maniplexes are a recent invention, and much is not known about them and their interplay with related objects, even in rank $n = 4$.

There is a natural way to associate a ranked poset $\Pos(\cM)$ to a maniplex $\cM$ \cite[Proposition 3.1]{poly-mani}. First, for each $0 \leq i \leq n-1$, the elements of rank $i$ (called \emph{$i$-faces}) are the connected components that remain in $\cM$ after removing all edges of color $i$. Then, if $F$ is an $i$-face and $G$ is a $j$-face, we define $F < G$ if $i < j$ and $F \cap G \neq \emptyset$. This induces a natural mapping from $\cM$ to $\Pos(\cM)$ where each flag of $\cM$ is sent to the chain of $\Pos(\cM)$ consisting of the faces that contain that flag. If $\cM$ is the flag graph of a polytope $\cP$, then there is a natural isomorphism between $\Pos(\cM)$ and $\cP$.

In general, we hope that $\Pos(\cM)$ contains all the information about $\cM$ so that we can recover $\cM$ from the poset. In order for this to happen, the maniplex must be \emph{faithful}, meaning that the natural map from $\cM$ to $\Pos(\cM)$ must be a bijection. Many operations on polytopes may not produce a polytope, but will produce a faithful maniplex (such as the \emph{mix} of polytopes, which constructs their minimal common cover; see \cite[Corollary 6.3]{paper1}). Several recent papers have explored the property of faithfulness (see \cite{poly-mani,sparse,faithful-thin}), and a recent paper by the authors set out a general theory of faithfulness in maniplexes (see \cite{paper1}). Aided by that framework, our goal is to characterize highly symmetric unfaithful maniplexes in low rank. The unfaithful 3-maniplexes such that the automorphism group has at most 2 orbits on the flags were classified in \cite[Section 5]{paper1}. Here we extend the analysis to rank 4 \emph{rotary} maniplexes, which includes the \emph{regular} maniplexes (where the automorphism group acts transitively on flags) and the \emph{chiral} maniplexes (where the automorphism group acts with 2 orbits, and adjacent flags are always in distinct orbits). In particular, since there are no unfaithful chiral $3$-maniplexes by \cite[Proposition 5.3]{paper1}, we describe here some unfaithful chiral maniplexes of minimum rank.

The possibilities in rank $3$ end up being tame enough that a full classification is possible. In rank $4$, the landscape is somewhat wilder. Nevertheless, we show that every unfaithful rotary $4$-maniplex either has one facet or vertex, or its automorphism group satisfies an additional relation from a brief list of possibilities. Furthermore, we exhibit many examples of each type of unfaithful rotary $4$-maniplex. Our analysis often depends on low-rank phenomena such as certain groups being dihedral. It seems likely that a similar characterization of unfaithful rotary $n$-maniplexes will be considerably more difficult for $n > 4$. 

We also shed further light on the number of chiral maniplexes compared to regular maniplexes. Constructing small chiral polytopes is notoriously difficult, and it is natural to wonder how much of a role polytopality plays -- in other words, is it similarly difficult to build small chiral maniplexes? We show that in rank 4, at least, the answer is no; there are abundant families of small chiral (unfaithful) $4$-maniplexes (see \cref{new-chiral-unf}). Indeed, the data at \cite{maniplex-data} show that more than 85\% of unfaithful rotary $4$-maniplexes with up to 5000 flags are chiral, and nearly 75\% of faithful non-polytopal rotary $4$-maniplexes with up to 5000 flags are chiral, whereas less than 5\% of rotary $4$-polytopes are chiral.

This paper is organized as follows. We review the essential definitions of maniplexes and faithfulness in Section 2. In Section 3, we explore the possibilities for unfaithful rotary $4$-maniplexes. First, we explore the regular case; we investigate the consequences of unfaithfulness at a group-theoretical level, and from this analysis we obtain a characterization of unfaithful regular $4$-maniplexes (see \cref{thm:unfaithful-reg}). 
Then we move to the chiral case and using a similar analysis on the rotation group we obtain strong combinatorial conditions on an unfaithful chiral $4$-maniplex (see \cref{thm:unfaithful-chiral}). As a result of \cref{thm:unfaithful-reg,thm:unfaithful-chiral}, we have essentially three types of unfaithful rotary $4$-maniplexes to explore, which we do in the following sections. In particular, Section~\ref{sec:cyclic-covers} considers \emph{unfaithful cyclic covers}, where there is a normal cyclic subgroup that causes the unfaithfulness; Section~\ref{sec:2-facet} studies unfaithful regular $4$-maniplexes with two facets (or vertices); and Section~\ref{sec:1-facet} lays out a general theory of rotary $n$-maniplexes with one facet, extending the theory of \cite{PellicerWilson_2021_RotaryOneFacet}. In each of these sections, several concrete families of unfaithful maniplexes are exhibited. Finally, we collect some open problems and comment on possible future work in Section~\ref{sec:problems}.

\section{Background}

\subsection{Maniplexes and automorphisms}

An \emph{$n$-maniplex} is an $n$-regular connected simple graph whose edges are colored with $\{0, \ldots, n-1\}$ such that every node is incident to an edge of each color, and whenever $|i-j| \geq 2$, the subgraph induced by the edges of colors $i$ and $j$ is a disjoint union of 4-cycles. 
The nodes are called \emph{flags}. 
If $\Phi$ is a flag, then $\Phi^i$ denotes the flag that is connected to $\Phi$ by an edge of color $i$; we say that $\Phi^i$ is \emph{$i$-adjacent} to $\Phi$. 
We extend this notation by writing $\Phi^{i_1, \ldots, i_m}$ to mean $(\Phi^{i_1, \ldots, i_{m-1}})^{i_m}$.

If $\cM$ is an $n$-maniplex, and we remove the edges of color $i$, then the connected components of what remains are the \emph{$i$-faces} of $\cM$. The $0$-faces are also called the \emph{vertices} of $\cM$, and the $(n-1)$-faces are called the \emph{facets} of $\cM$. Observe that the facets of $\cM$ are $(n-1)$-maniplexes, and the vertices are too after we re-index by subtracting 1 from every color. (The latter maniplexes are usually called the \emph{vertex-figures} of $\cM$.)

A maniplex is \emph{orientable} if it is bipartite (as a graph), otherwise it is \emph{non-orientable}.

The \emph{dual} of an $n$-maniplex $\cM$, denoted $\cM^\delta$, is obtained from $\cM$ by changing every edge color $i$ to $n-i-1$. The dual of a maniplex is itself a maniplex. The facets (resp. vertices) of $\cM^\delta$ are the duals of the vertices (resp. facets) of $\cM$. Since the dual of a maniplex is a maniplex (with many of its properties preserved), we can often assume something about the structure of $\cM$ up to duality by replacing $\cM$ with $\cM^\delta$ whenever it is convenient.

Consider the universal string Coxeter group of rank $n$:
\[ W_n = \langle r_0, \ldots, r_{n-1} \mid r_i^2 = 1 \textrm{ for all $i$ }, (r_i r_j)^2 = 1 \textrm{ for all $i,j$ with $|i-j|\geq 2$} \rangle. \]
Then every $n$-maniplex $\cM$ admits an action of $W_n$ on the flags, called the \emph{flag action}, induced by defining $\Phi^{r_i} = \Phi^i$. 
The \emph{connection group} (also called the \emph{monodromy group}) of $\cM$, denoted $\Conn(\cM)$, is the image of this action. That is, it is the permutation group on the flags that the action of $W_n$ induces. 

An \emph{automorphism} of a maniplex $\cM$ is a bijection of the flags that preserves adjacency and the colors of the edges. In other words, it is a graph automorphism that preserves the edge colors. By definition, this means that the action of the automorphism group commutes with the flag action of $W_n$, so that for every flag $\Phi$, automorphism $\alpha$, and $w \in W_n$ we have $\Phi^w \alpha = (\Phi \alpha)^w$. (We will write automorphisms on the right throughout.) 
An automorphism $\sigma$ of a maniplex $\cM$ is a \emph{rotation} if there is a path of even length connecting any flag to its image under $\sigma$.

The automorphism group of $\cM$ is denoted $\aut(\cM)$, and it acts freely (semiregularly) on the flags. If the action is transitive, then $\cM$ is called \emph{regular} (or sometimes, \emph{reflexible}). If the action of $\aut(\cM)$ has two orbits on the flags, with adjacent flags never in the same orbit, then $\cM$ is called \emph{chiral}. A maniplex is \emph{rotary} if it is either regular or chiral. Equivalently, a maniplex is rotary if its \emph{rotation group} $\aut^+(\cM)$ (the group consisting of all rotations) acts transitively on the set of flags connected to a given base flag by a path of even length (this is either half of the flags or all of them depending on whether $\cM$ is orientable or not).

If $\cM$ is regular, then there is a standard presentation for its automorphism group. Fix a base flag $\Phi$. Then for each $0 \leq i \leq n-1$, there is an automorphism $\rho_i$ such that $\Phi \rho_i = \Phi^i$. Then
\[ \aut(\cM) = \langle \rho_0, \rho_1, \ldots, \rho_{n-1} \rangle. \]
Furthermore, these generators satisfy at least the relations 
\begin{equation}
\label{eq:invs}
\rho_i^2 = 1 \textrm{ for $0 \leq i \leq n-1$ }
\end{equation}
and
\begin{equation}
\label{eq:comm}
(\rho_i \rho_j)^2 = 1 \textrm{ for $0 \leq i,j \leq n-1$ with $|i-j| \geq 2$. }
\end{equation}
In other words, there is a group epimorphism from $W_n$ to $\aut(\cM)$ that sends each $r_i$ to $\rho_i$. (To be clear, this is not an action epimorphism!) Furthermore, the fact that a maniplex is simple implies that no $\rho_i$ is trivial, and that $\rho_i \neq \rho_j$ if $i \neq j$. 

Conversely, given a group $\G = \langle \rho_0, \ldots, \rho_{n-1} \rangle$ satisfying \cref{eq:invs,eq:comm} such that no $\rho_i$ is trivial and every $\rho_i$ is distinct, the Cayley graph of $\G$ with respect to this generating set is a regular $n$-maniplex $\cM$ such that $\aut(\cM) = \G$. Thus, when working with regular maniplexes, no information is lost by simply working with their automorphism groups.

If $\cM$ is rotary, then after fixing a base flag $\Phi$, there are automorphisms $\s_1, \ldots, \s_{n-1}$ such that $\Phi \s_i = \Phi^{i,i-1}$. These generate the rotation group $\aut^+(\cM)$, and they satisfy
\begin{equation}
\label{eq:ch-invs}
(\s_i \cdots \s_j)^2 = 1 \textrm{ for $1 \leq i < j \leq n-1$. }
\end{equation}
Furthermore, since $\cM$ is simple, no $\s_i$ or $\s_i \s_{i+1} \cdots \s_j$ is trivial, with $1 \leq i < j \leq n-1$. 
Notice that if $\cM$ is regular then $\s_i=\rho_{i-1}\rho_i$, and $\gen{\s_1,\ldots,\s_{n-1}}$ has index two or one in $\gen{\rho_0,\ldots,\rho_{n-1}}$, depending on whether $\cM$ is orientable or not, respectively.

As with regular maniplexes, given a group $\G = \langle \s_1, \ldots, \s_{n-1} \rangle$ satisfying \cref{eq:ch-invs} and with no $\s_i$ or $\s_i \cdots \s_j$ trivial, it is possible to build an orientable rotary maniplex $\cM$ from $\G$: For each $\gamma\in \G$ draw an edge of color 0 connecting two flags and call them $(\gamma,0)$ and $(\gamma,1)$. Then, for every $i\in\{1,2,\ldots,n-1\}$ and every $\gamma\in \G$, connect $(\gamma,0)$ to $(\sigma_1\sigma_2\cdots \sigma_i \gamma, 1)$ with an edge of color $i$. 
The resulting colored graph $\cM(\G)$ is an orientable rotary maniplex such that $\aut^+(\cM(\G)) = \G$.
It is known that $\cM(\G)$ is regular if and only if there is an automorphism of $\G$ that inverts $\s_1$, maps $\s_2$ to $\s_1 \s_2^{-1} \s_1^{-1}$, and fixes all the other generators; otherwise, $\cM(\G)$ is chiral. Note that such an automorphism sends $\s_1 \s_2 \s_3$ to 
\[ \s_1^{-1} (\s_1 \s_2^{-1} \s_1^{-1}) \s_3 = \s_2^{-1} \s_1^{-1} \s_3 = \s_1 \s_2 \s_3, \]
with the last equality following from the fact that $\s_1 \s_2$ has order 2. In fact, it is equivalent to say that $\cM(\G)$ is regular if and only if there is an automorphism of $\G$ that inverts $\s_1$, fixes $\s_1 \s_2 \s_3$, and fixes $\s_3$ through $\s_{n-1}$.

If $w$ is a word in $\{ \s_1, \ldots, \s_{n-1} \}$, then we define its \emph{enantiomorph} $\overline{w}$ to be $w$ but with $\s_1$ replaced by $\s_1^{-1}$ and $\s_2$ replaced with $\s_1 \s_2^{-1} \s_1^{-1}$.
Note that if $\cM$ is regular, then whenever the relation $w = 1$ holds in $\aut^+(\cM)$, the relation $\overline{w} = 1$ also holds, since there is a group automorphism that inverts $\s_1$ and sends $\s_2$ to $\s_1 \s_2 \s_1^{-1}$.
In particular, if there is a word $w$ such that $w$ and $\overline{w}$ have different orders in $\aut^+(\cM)$, it follows that $\cM$ is chiral.

If $\cM$ is an $n$-maniplex and $\G = \aut(\cM)$ or $\aut^+(\cM)$, we write $\G_i$ to denote the stabilizer of the base $i$-face of $\cM$ in $\G$. In particular, if $\cM$ is regular and $\G = \aut(\cM)$, then
\[ \G_i = \gen{\rho_j \mid j \neq i}. \]
If $\cM$ is a chiral $4$-maniplex and $\G = \aut^+(\cM)$, then
\[ \G_0 = \gen{\s_2, \s_3}, \; \G_1 = \gen{\s_1 \s_2, \s_3}, \; \G_2 = \gen{\s_1, \s_2 \s_3}, \; \G_3 = \gen{\s_1, \s_2}. \]

Let $\cM$ be a rotary maniplex. For every $i\in\{1,\ldots,n-1\}$ let $p_i$ be the order of $\sigma_i$. Then we say that $\cM$ has \emph{type} (or \emph{Schläfli type}) $\{p_1,\ldots,p_{n-1}\}$. We define
\[ [p,q,r] = \gen{\rho_0, \rho_1, \rho_2, \rho_3 \mid (\rho_i \rho_j)^{p_{ij}}}, \]
where $p_{ii} = 1$, $p_{ij} = 2$ if $|i-j| \geq 2$, $p_{01} = p, p_{12} = q,$ and $p_{23} = r$. This group has rotation group
\[ [p,q,r]^+ = \gen{\s_1, \s_2, \s_3 \mid \s_1^{p}, \s_2^q, \s_3^r, (\s_1 \s_2)^2, (\s_1 \s_2 \s_3)^2, (\s_2 \s_3)^2}. \]
We will use $\{p,q,r\}$ to denote the universal maniplex of type $\{p,q,r\}$, whose automorphism group is precisely $[p,q,r]$. 

We frequently want to build quotients of automorphism groups in a strict sense, where the generators of the first group are sent to the corresponding generators in the second group. Given groups $\G = \gen{x_1,\ldots,x_n}$ and $\Lambda = \gen{y_1,\ldots,y_n}$, we say that $\G$ \emph{covers} $\Lambda$ or $\Lambda$ is a \emph{quotient} of $\G$ if there is a group homomorphism sending each $x_i$ to $y_i$. Such a homomorphism must be surjective.

If $\cM$ is a regular maniplex of type $\{p,q,r\}$, then its automorphism group is a quotient of $[p,q,r]$. Similarly, a rotary maniplex of type $\{p,q,r\}$ has a rotation group that is a quotient of $[p,q,r]^+$. Since we can build a regular $4$-maniplex from a quotient of $[p,q,r]$ (as long as the quotient is not too degenerate), we often specify a regular $4$-maniplex by giving a presentation for its automorphism group. We typically do so using notation such as
\[ \G = [4,4,4] / (\rho_0 = \rho_3, (\rho_0 \rho_1 \rho_2 \rho_3)^4). \]
This is shorthand for the group that has the defining relations for $[4,4,4]$, with the additional relators and/or relations given. We will use similar notation to describe the rotation groups of orientable rotary maniplexes. 

Every $n$-maniplex $\cM$ admits a \emph{trivial extension}, an $(n+1)$-maniplex with two facets isomorphic to $\cM$ and where $r_n$ commutes with $r_{n-1}$. In other words, we take two copies of $\cM$ and add a matching $r_n$ in the obvious way, where each flag in one copy is matched to the ``same'' flag in the other copy. If $\cM$ is regular, then so is its trivial extension. In particular, if $\cM$ has automorphism group $[p_1, \ldots, p_{n-1}] / \mathcal{R}$ for some set of relators $\mathcal{R}$, then the trivial extension has automorphism group $[p_1, \ldots, p_{n-1}, 2] / \mathcal{R}$.

\subsection{Mixing}

Given groups $\G = \gen{x_1, \ldots, x_n}$ and $\Lambda = \gen{y_1, \ldots, y_n}$, their \emph{mix} (also called \emph{parallel product}) is 
\[ \G \mix \Lambda = \gen{(x_1,y_1), \ldots, (x_n,y_n)} \leq \G \times \Lambda. \]
Writing $z_i$ for $(x_i, y_i)$, we note that $|z_{i_1} \cdots z_{i_m}| = \lcm(|x_{i_1} \cdots x_{i_m}|, |y_{i_1} \cdots y_{i_m}|)$. The group $\G \mix \Lambda$ is the minimal common cover of $\G$ and $\Lambda$. See \cite{parallel-product} for more details.

In our applications, $\G$ and $\Lambda$ will be rotation groups of orientable rotary $4$-maniplexes. In particular, note that $\aut^+(\cM) \mix \aut^+(\cN)$ will satisfy \cref{eq:ch-invs}, and so will be the rotation group of a unique orientable rotary maniplex. We denote that maniplex by $\cM \mix \cN$ and also call it the mix. In particular, if $\cM$ has Schl\"afli symbol $\{p, q, r\}$ and $\cN$ has Schl\"afl symbol $\{p', q', r'\}$, then $\cM \mix \cN$ has Schl\"afli symbol $\{\lcm(p,p'), \lcm(q,q'), \lcm(r,r')\}$.

To determine the index of $\G \mix \Lambda$ in $\G \times \Lambda$, it is useful to employ the \emph{comix} $\G \comix \Lambda$. This is the largest common quotient of $\G$ and $\Lambda$, and it can be obtained from $\G$ by adding the defining relators of $\Lambda$ to a presentation of $\G$ but changing each $y_i$ to $x_i$. The index of $\G \mix \Lambda$ in $\G \times \Lambda$ is precisely $|\G \comix \Lambda|$. See \cite{Cun2012_MixingChiralPolytopes} for more details.

\subsection{Faithfulness}

Maniplexes were introduced to unify the theory of maps and the theory of abstract polytopes. In particular, they help solve a problem in the abstract polytope community: many natural operations on polytopes sometimes produce structures that are not quite polytopes. However, they nearly always produce maniplexes, so working within this larger category makes it easier to study polytopes. 

Abstract polytopes are defined in terms of partially-ordered sets with a rank function that are similar to the face-lattice of a convex polytope. To each abstract polytope $\cP$, we can associate its \emph{flag graph} $\fl(\cP)$, whose nodes are the maximal chains of $\cP$ (which we also call flags), and where we connect each maximal chain $\Phi$ via an edge of color $i$ to the chain $\Phi^i$,
obtained by changing the element of rank $i$ in $\Phi$. If $\cP$ has rank $n$, then $\fl(\cP)$ is an $n$-maniplex.

Conversely, given an $n$-maniplex $\cM$, we can build a ranked poset $\Pos(\cM)$ as follows. We start with a unique minimal element of rank $-1$ and maximal element of rank $n$. The elements of rank $i$ are the $i$-faces of $\cM$. We define the partial order by saying that $F < G$ whenever $F$ is an $i$-face and $G$ is a $j$-face with $i < j$ and $F \cap G \neq \emptyset$. (This is well-defined by \cite[Proposition 3.1]{poly-mani}.) Note that there is a natural map from $\cM$ to $\Pos(\cM)$, where each flag of $\cM$ is sent to the maximal chain of faces that contain that flag. A maniplex is called \emph{faithful} if this map  is bijective. 
Equivalently, if we write $F_i(\Phi)$ for the $i$-face of the flag $\Phi$, then $\cM$ is faithful if and only if, for every flag $\Phi$ we have
\[ \bigcap_{0 \leq i \leq n-1} F_i(\Phi) = \{\Phi\}. \] 
In fact, the map from $\cM$ to the chains of $\Pos(\cM)$ is always surjective (see \cite[Lemma 3.2]{poly-mani}), so we may equivalently think that $\cM$ is faithful if and only if this map is injective.

Faithfulness in maniplexes has appeared in several papers (see \cite{sparse,poly-mani,faithful-thin}), and the basic theory was recently described in \cite{paper1}. Here we mention a few key results that we will use in this paper.

\begin{proposition}[Proposition 3.2 of \cite{paper1}]
\label{one-face}
An $n$-maniplex with a single $i$-face for any $0 \leq i \leq n-1$ is unfaithful.
\end{proposition}

\begin{proposition}
\label{has-one-face}
A regular $4$-maniplex with $\aut(\cM) = \langle \rho_0, \rho_1, \rho_2, \rho_3 \rangle$ has one facet if and only if $\rho_3 \in \gen{\rho_0, \rho_1, \rho_2}$ and one vertex if and only if $\rho_0 \in \gen{\rho_1, \rho_2, \rho_3}$. 

A chiral $4$-maniplex with $\aut(\cM) = \langle \s_1, \s_2, \s_3 \rangle$ has one facet if and only if $\s_3 \in \gen{\s_1, \s_2}$ and one vertex if and only if $\s_1 \in \gen{\s_2, \s_3}$.
\end{proposition}

\begin{proof}
These all follow immediately from the observation that (for regular and chiral maniplexes), $\cM$ has a single $i$-face if and only if the stabilizer of the base $i$-face is the entire automorphism group.
\end{proof}

\begin{proposition}[Corollary 4.3 of \cite{paper1}]
\label{reg-chain-stab}
Let $\cM$ be a regular $n$-maniplex, and let $\G = \aut(\cM)$. Then $\cM$ is faithful if and only if
\[ \G_0 \cap \cdots \cap \G_{n-1} = \{1\}, \]
where $\G_i$ is the stabilizer in $\G$ of the base $i$-face.
\end{proposition}

\begin{proposition}[Corollary 4.12 of \cite{paper1}]
\label{ch-chain-stab}
Let $\cM$ be a chiral $n$-maniplex, and let $\G = \aut^+(\cM)$. Then $\cM$ is faithful if and only if
\[ \G_0 \cap \cdots \cap \G_{n-1} = \{1\}\]
and 
\[ \s_1 \G_0 \cap \G_1 \cap \cdots \cap \G_{n-1} = \emptyset, \]
where $\G_i$ is the stabilizer in $\G$ of the base $i$-face.
\end{proposition}

\section{Unfaithful rotary 4-maniplexes}

Our first goal is to determine the full range of possibilities for an unfaithful rotary $4$-maniplex, using \cref{reg-chain-stab,ch-chain-stab}. Then we will investigate each way of being unfaithful in more detail in separate sections.

First, \cref{one-face} says that a 4-maniplex with one facet or vertex is unfaithful. We will explore these in Section~\ref{sec:1-facet}. For now, let us try to see what can be said about unfaithful rotary 4-maniplexes with at least 2 facets and 2 vertices. We start with a technical lemma.

\begin{lemma}
\label{r01-int-r23}
Suppose $\cM$ is a regular $4$-maniplex of type $\{p,q,r\}$ with at least two vertices and at least two facets. Then
\[ \langle \rho_0, \rho_1 \rangle \cap \langle \rho_2, \rho_3 \rangle \leq     \{(\rho_2 \rho_3)^{r/2}, \rho_3 (\rho_2 \rho_3)^{r/2} \} \cap \{\rho_0 (\rho_0 \rho_1)^{p/2}, (\rho_0 \rho_1)^{p/2}. \}
\]
\end{lemma}

\begin{proof}

Let $\alpha \in \langle \rho_0, \rho_1 \rangle \cap \langle \rho_2, \rho_3 \rangle$ with $\alpha\neq 1$. Since $\alpha\in \gen{\rho_0, \rho_1}$ it has to be one of the elements of $\gen{\rho_2,\rho_3}$ that commutes with $\rho_3$; that is, $\alpha \in \{\rho_3, (\rho_2 \rho_3)^{r/2}, \rho_3 (\rho_2 \rho_3)^{r/2} \}$.
Analogously, $\alpha \in \{\rho_0, (\rho_0 \rho_1)^{p/2}, \rho_0 (\rho_0 \rho_1)^{p/2} \}$.

Now, if $\alpha = \rho_0$, then $\rho_0 \in \gen{\rho_1, \rho_2, \rho_3}$ and so $\cM$ has one vertex by \cref{has-one-face}. Similarly, if $\alpha = \rho_3$, then $\cM$ has one facet. So, since $\cM$ has at least 2 vertices and facets, we have 
\[
    \alpha \in \{(\rho_2 \rho_3)^{r/2}, \rho_3 (\rho_2 \rho_3)^{r/2} \} \cap \{\rho_0 (\rho_0 \rho_1)^{p/2}, (\rho_0 \rho_1)^{p/2}. \}
\]
\end{proof}

It is important to point out that in the previous lemma, we used strongly that the groups $\left\langle \rho_{0}, \rho_{1} \right\rangle $ and $\left\langle \rho_{2}, \rho_{3} \right\rangle $ are dihedral groups. 
This is a good sign that extending our techniques to higher rank maniplexes will be difficult.

Now we can characterize the ways that a regular $4$-maniplex can be unfaithful.

\begin{theorem}
\label{thm:unfaithful-reg}
A regular $4$-maniplex $\cM$ of type $\{p,q,r\}$ is unfaithful if and only if it satisfies one of the following:
\begin{enumerate}
    \item\label{case1} $\cM$ has one facet or one vertex.
    \item\label{case2} $\cM$ is non-orientable, $p$ and $r$ are even, and the relation $(\rho_0 \rho_1)^{p/2} = \rho_3 (\rho_2 \rho_3)^{r/2}$ holds. In this case, $\cM$ has at most two facets.
    \item\label{case3} $\cM$ is non-orientable, $p$ and $r$ are even, and the relation $\rho_0 (\rho_0 \rho_1)^{p/2} = (\rho_2 \rho_3)^{r/2}$ holds. In this case, $\cM$ has at most two vertices. 
    \item\label{case4} The parameters $p$ and $r$ are even and the relation $\rho_0 (\rho_0 \rho_1)^{p/2} = \rho_3 (\rho_2 \rho_3)^{r/2}$ holds. In this case, $\cM$ has at most two facets and at most two vertices.
    \item\label{case5} The parameters $p$ and $r$ are even and the relation $(\rho_0 \rho_1)^{p/2} = (\rho_2 \rho_3)^{r/2}$ holds.
\end{enumerate}
Furthermore, cases (ii)-(v) are mutually exclusive.
\end{theorem}

\begin{proof}
In light of \cref{one-face}, it suffices to prove that a regular $4$-maniplex $\cM$ with more than one facet and more than one vertex is unfaithful if and only if it is covered by one of the cases~(ii)-(v).

Let $\G = \aut(\cM)$.
By \cref{reg-chain-stab}, $\cM$ is unfaithful if and only if the group
\[ \G_{[\Phi]} = \G_0 \cap \G_1 \cap \G_2 \cap \G_3 \]
is non-trivial. Let us first focus on
\[ \G_1 \cap \G_2 = \langle \rho_0, \rho_2, \rho_3 \rangle \cap \langle \rho_0, \rho_1, \rho_3 \rangle. \]

Clearly $\langle \rho_0, \rho_3 \rangle \leq \G_1 \cap \G_2$. If $\G_1 \cap \G_2 = \langle \rho_0, \rho_3 \rangle$, then $\G_{[\Phi]} \leq \langle \rho_0, \rho_3 \rangle$. Since $\cM$ has more than one vertex, $\rho_0 \not \in \G_0 \leq \G_{[\Phi]}$ (by \cref{has-one-face}), and similarly $\rho_3 \not \in \G_{[\Phi]}$. Furthermore, $\rho_0 \rho_3 \not \in \G_0 \leq \G_{[\Phi]}$ for the same reason.  
So if $\G_1 \cap \G_2 = \langle \rho_0, \rho_3 \rangle$ (and $\cM$ has multiple facets and vertices) then $\G_{[\Phi]}$ is trivial, and so $\cM$ is faithful.

Now let us assume that $\G_1 \cap \G_2$ contains an element $\beta$ outside of $\langle \rho_0, \rho_3 \rangle$. 
We have $\G_1 \cong \langle \rho_0 \rangle \times \langle \rho_2, \rho_3 \rangle$, the direct product $C_2 \times D_r$ where $D_r$ is the dihedral group of order $2r$. An element $\beta \in \G_1$ has the form $\rho_0^i \beta'$ with $i \in \{0,1\}$ and $\beta' \in \langle \rho_2, \rho_3 \rangle$. Note that $\beta' = \rho_0^i \beta \in \G_1 \cap \G_2$, so without loss of generality we may assume that $\beta \in \langle \rho_2, \rho_3 \rangle \cap \langle \rho_0, \rho_1, \rho_3 \rangle$. Then $\beta = \alpha \rho_3^j$ for some $\alpha \in \langle \rho_0, \rho_1 \rangle$ and $j \in \{0,1\}$, and $\beta \rho_3^j = \alpha \in \G_1 \cap \G_2$. Furthermore, since $\beta \rho_3^j \in \langle \rho_2, \rho_3 \rangle$, this shows that $\alpha \in \langle \rho_2, \rho_3 \rangle \cap \langle \rho_0, \rho_1 \rangle$. So, setting $H = \langle \rho_0, \rho_1 \rangle \cap \langle \rho_2, \rho_3 \rangle$, we see that $H$ must be non-trivial if $\cM$ has at least 2 vertices and facets. 

Now, by \cref{r01-int-r23}, we have
\[
    H \leq \{(\rho_2 \rho_3)^{r/2}, \rho_3 (\rho_2 \rho_3)^{r/2} \} \cap \{\rho_0 (\rho_0 \rho_1)^{p/2}, (\rho_0 \rho_1)^{p/2} \}.
\]
This gives us 4 possible relations to consider, all of which require $p$ and $r$ to be even.

The first is that $(\rho_0 \rho_1)^{p/2} = (\rho_2 \rho_3)^{r/2}$. Then note that $(\rho_0 \rho_1)^{p/2}$ is central in $\aut(\cM)$, and $\cM$ is a double-cover of a maniplex of type $\{p/2, q, r/2\}$. 

The next possibility is that $(\rho_0 \rho_1)^{p/2} = \rho_3 (\rho_2 \rho_3)^{r/2}$. Since the left is an even word and the right is an odd word, this means $\cM$ is non-orientable. Now, multiplying on the right by $\rho_2$ gives us
\[ (\rho_0 \rho_1)^{p/2} \rho_2 = (\rho_3 \rho_2)^{\frac{r}{2}+1}. \]
Thus $(\rho_3 \rho_2)^{\frac{r}{2}+1} \in \G_3 = \langle \rho_0, \rho_1, \rho_2 \rangle$, from which it follows that $(\rho_2 \rho_3)^2 \in \G_3$. Then $\G_3$ contains
\[ \langle \rho_0, \rho_1, \rho_2, \rho_3 \rho_2 \rho_3 \rangle, \]
which is a subgroup of index at most 2 in $\G$, so that $\cM$ has at most 2 facets. Similarly, if $\rho_0 (\rho_0 \rho_1)^{p/2} = (\rho_2 \rho_3)^{r/2}$, then $\cM$ is non-orientable and has at most 2 vertices. Finally, a similar argument for when $\rho_0 (\rho_0 \rho_1)^{p/2} = \rho_3 (\rho_2 \rho_3)^{r/2}$ shows that in this case, $\cM$ has at most 2 vertices and at most 2 facets (with no implications about its orientability).

All that remains to show is that cases~(ii)-(v) are mutually exclusive. Indeed, if some two of these relations hold, then either $\rho_0$ or $\rho_3$ is trivial, or $\rho_0 = \rho_3$, none of which can be true in a maniplex.
\end{proof}

\begin{corollary}
A regular $4$-maniplex of type $\{p,q,r\}$ with $p$ or $r$ odd is unfaithful if and only if it has one facet or one vertex.
\end{corollary}

\begin{corollary}
If $\cM$ is a regular $4$-maniplex of type $\{p,q,r\}$ with more than two facets and more than two vertices, then $\cM$ is unfaithful if and only if $p$ and $r$ are even and the relation $(\rho_0 \rho_1)^{p/2} = (\rho_2 \rho_3)^{r/2}$ holds.
\end{corollary}

We will explore case~\ref{case1} in \cref{sec:1-facet}, cases~\ref{case2}-\ref{case4} in \cref{sec:2-facet}, and case~\ref{case5} in \cref{sec:cyclic-covers}.

Now suppose instead that $\cM$ is chiral, with at least two facets and vertices, and let $\G = \aut(\cM) = \langle \s_1, \s_2, \s_3 \rangle$. We first consider an ``easy'' way to be unfaithful.

    \begin{proposition} \label{char-of-H}
    Let $\cM$ be a chiral $4$-maniplex, and let $H = \langle \s_1 \rangle \cap \langle \s_3 \rangle$. Then:
    \begin{enumerate}
        \item\label{item:unfaithful} If $H$ is non-trivial then $\cM$ is unfaithful,
        \item\label{item:normal} $H \trianglelefteq \aut(\cM)$, and
        \item\label{item:same-number} $\aut(\cM) / H$ is the rotation group of an orientable rotary $4$-maniplex with the same number of facets and vertices as $\cM$.
    \end{enumerate}
    \end{proposition}

    \begin{proof}
    \ref{item:unfaithful}: If $H$ is non-trivial, then there are integers $a$ and $b$ such that $\s_1^a = \s_3^b \neq 1$ and $H = \gen{\s_1^a} = \langle \s_3^b \rangle$. Then since $\s_3 \in \G_0 \cap \G_1$ and $\s_1 \in \G_2 \cap \G_3$, it follows that $\s_1^a = \s_3^b \in \G_0 \cap \G_1 \cap \G_2 \cap \G_3$, and so $\cM$ is unfaithful by \cref{ch-chain-stab}.

    \ref{item:normal}: First note that $\aut(\cM) = \langle \s_1, \s_1 \s_2 \s_3, \s_3 \rangle$. It is clear that $H^{\s_1} = H^{\s_3} = H$. We also have
    \[ (\s_1 \s_2 \s_3) \sigma_{1} (\s_1 \s_2 \s_3) = \sigma_1 \sigma_2 \sigma_3 \sigma_1 (\sigma_2 \sigma_3 \sigma_2 \sigma_3) \sigma_1 \sigma_2 \sigma_3 = \sigma_2 \sigma_3 \sigma_1 \sigma_2 \sigma_3 = \sigma_{1}^{-1},\]
    and so $H^{\s_1 \s_2 \s_3} = H$. It follows that $H$ is normal. 

    \ref{item:same-number}: Let $\G = \aut(\cM)$. Observe that $H \leq \G_0 \cap \G_3$, and the number of vertices (resp. facets) of the orientable rotary maniplex with rotation group $\G/H$ is $[\G/H : \G_0/H]$ (resp. $[\G/H: \G_3/H]$). This is equal to $[\G: \G_0]$ (resp. $[\G: \G_3]$), which is the number of vertices (resp. facets) of $\cM$.
    \end{proof}

    We will further investigate chiral unfaithful maniplexes with $\s_1^a = \s_3^c$ in Section~\ref{sec:cyclic-covers}.

    Let us show that for chiral maniplexes, we have already covered the only possibilities.

    \begin{theorem}
    \label{thm:unfaithful-chiral}
    A chiral $4$-maniplex is unfaithful if and only if it either has one facet or vertex, or the relation $\s_1^a = \s_3^c$ holds for some non-trivial $a$ and $c$.
    \end{theorem}

    \begin{proof}
    Suppose $\cM$ is an unfaithful chiral $4$-maniplex, with $\G = \aut(\cM)$. By \cref{ch-chain-stab}, one of the following is true:
    \[ \G_0 \cap \G_1 \cap \G_2 \cap \G_3 \neq  \{1\} \]
    or
    \[ \s_1 \G_0 \cap \G_1 \cap \G_2 \cap \G_3 \neq \emptyset. \]
    Let us first consider 
    \[ \G_1 \cap \G_2 = \langle \s_1 \s_2, \s_3 \rangle \cap \langle \s_1, \s_2 \s_3 \rangle. \]
    Clearly $\s_1 \s_2 \s_3$ lies in this intersection, so the only question is whether the intersection might contain more. Let us assume that $\G_1 \cap \G_2$ properly contains $\langle \s_1 \s_2 \s_3 \rangle$. Note that $\G_1$ and $\G_2$ are dihedral, so in this case the intersection must contain $\s_1^a$ for some $a$ and $\s_3^c$ for some $c$. 
    If $\s_1^a$ has order greater than $2$, then the only possible element of $\G_1$ that this could be equal to is a power of $\s_3$, and so $H = \langle \s_1 \rangle \cap \langle \s_3 \rangle \neq 1$.
    Analogously, if $\s_3^c$ has order greater than 2, then $H \neq 1$.
    Otherwise, if $\s_1^a$ and $\s_3^c$ both have order 2, then $p$ and $r$ are even, $a = p/2$, and $c = r/2$, and then 
    \[ \G_1 \cap \G_2 = \langle \s_1^{p/2}, \s_1 \s_2 \s_3 \rangle = \langle \s_3^{r/2}, \s_1 \s_2 \s_3 \rangle, \]
    with $\s_1^{p/2} = \s_1 \s_2 \s_3^{1+r/2}$. Now, recall
that a chiral maniplex has no group automorphism that fixes $\s_1$ and $\s_1 \s_2 \s_3$ while inverting $\s_3$. However, consider conjugation by $\s_1^{p/2}$. Clearly this fixes $\s_1$. Note that 
    \[ (\s_1 \s_2 \s_3) \s_1 = 
    (\s_1 \s_2 \s_3)^2 \s_2 \s_3 = \s_2 \s_3 = \s_1^{-1} (\s_1 \s_2 \s_3). \]
    Similarly,
    \[ \s_3 (\s_1 \s_2 \s_3) = \s_1 \s_2 (\s_1 \s_2 \s_3)^2 = \s_1 \s_2 = (\s_1 \s_2 \s_3) \s_3^{-1}. \]
    Thus, conjugation by $\s_1 \s_2 \s_3$ inverts both $\s_1$ and $\s_3$. In particular, $\s_1 \s_2 \s_3$ commutes with $\s_1^{p/2}$ and $\s_3^{r/2}$. Then
    \[ \s_1^{p/2} (\s_1 \s_2 \s_3) \s_1^{p/2} = (\s_1 \s_2 \s_3), \]
    and
    \[ \s_1^{p/2} \s_3 \s_1^{p/2} = (\s_1 \s_2 \s_3) \s_3^{r/2} \s_3 (\s_1 \s_2 \s_3 \s_3^{r/2}) = (\s_1 \s_2 \s_3) \s_3 (\s_1 \s_2 \s_3) = \s_3^{-1}. \]
    Since conjugation by $\s_1^{p/2}$ fixes $\s_1$ and $\s_1 \s_2 \s_3$ while inverting $\s_3$, this shows that $\cM$ is not chiral, a contradiction. Thus we must have $\G_1 \cap \G_2 = \langle \s_1 \s_2 \s_3 \rangle$. 
    
    Now, the only way for
    \[ \G_0 \cap \G_1 \cap \G_2 \cap \G_3 \]
    to be non-trivial is if it contains $\s_1 \s_2 \s_3$. In this case, $\s_1 \s_2 \s_3 \in \G_3 = \langle \s_1, \s_2 \rangle$, which implies that $\s_3 \in \G_3$; in this case $\cM$ has only one facet. So if $\cM$ has more than one facet, $\G_1 \cap \G_2 \cap \G_3$ must be trivial. 

    Finally, the only possibility left is that
    \[ \s_1 \G_0 \cap \G_1 \cap \G_2 \cap \G_3 \]
    is nonempty. Since $\G_1 \cap \G_2 \cap \G_3$ is trivial, this only happens if $1 \in \s_1 \G_0$, which is true only if $\s_1 \in \G_0$, which would imply that $\cM$ has only one vertex. Thus, the only unfaithful chiral 4-maniplexes with more than one facet and vertex are those whose automorphism groups satisfy $\s_1^a = \s_3^c$. 
    \end{proof}

    \begin{corollary}
    \label{cor:cyc-cover-is-chiral}
    If $\cM$ is an unfaithful rotary $4$-maniplex of type $\{p,q,r\}$ such that a non-trivial relation $\s_1^a = \s_3^c$ holds in $\aut^+(\cM)$, and if $a < p/2$, then $\cM$ is chiral.
    \end{corollary}

    \begin{proof}
    By \cref{thm:unfaithful-reg}, the only such relation that can hold for an orientable regular $4$-maniplex is $\s_1^{p/2} = \s_3^{r/2}$, and the result follows.
    \end{proof}

\section{Unfaithful cyclic covers}
\label{sec:cyclic-covers}

We saw in \cref{thm:unfaithful-reg,thm:unfaithful-chiral} that one way to be unfaithful is to have a relation of the form $(\rho_0 \rho_1)^a = (\rho_2 \rho_3)^c$ 
or $\s_1^a = \s_3^c$ in $\aut(\cM)$. (This is case~\ref{case5} in \cref{thm:unfaithful-reg}.) In this case, $(\rho_0 \rho_1)^a$ (or $\s_1^a$) generates a normal cyclic subgroup, and the quotient by this subgroup may be faithful or not. We will call these maniplexes \emph{unfaithful cyclic covers}.

\begin{proposition}
Suppose $\cM$ is a regular unfaithful cyclic cover of type $\{p, q, r\}$. If $\cM$ has more than one facet and more than one vertex, then $\cM / \langle (\rho_0 \rho_1)^{p/2} \rangle$ is faithful.
\end{proposition}

\begin{proof}
Let $\overline{\cM} = \cM / \langle (\rho_0 \rho_1)^{p/2} \rangle$ and note that $\overline{\cM}$ is a regular maniplex of type $\{p/2,q,r/2\}$.
By essentially the same proof as \cref{char-of-H} \ref{item:same-number}, $\overline{\cM}$ has the same number of facets and vertices as $\cM$. By assumption then, $\overline{\cM}$ has more than one facet and vertex. Suppose that $\overline{\cM}$ is unfaithful. Then one of the relations from \cref{thm:unfaithful-reg} holds in $\aut(\overline{\cM})$. Given such a relation $\overline{\alpha} = \overline{\beta}$ (as words in $\overline{\rho_i}$), either the relation $\alpha = \beta$ holds in $\aut(\cM)$, or $\alpha (\rho_0 \rho_1)^{p/2} = \beta$ holds. But this contradicts  \cref{r01-int-r23} applied to $\cM$ since $\beta$ will either be $(\rho_2 \rho_3)^{r/4}$ or $\rho_3 (\rho_2 \rho_3)^{r/4}$ rather than $(\rho_2 \rho_3)^{r/2}$ or $\rho_3 (\rho_2 \rho_3)^{r/2}$.
\end{proof}

In other words, an unfaithful cyclic cover with multiple facets and vertices is only unfaithful because of the relation $(\rho_0 \rho_1)^{p/2} = (\rho_2 \rho_3)^{r/2}$.

Let us now describe a family of small unfaithful rotary maniplexes that will be used as an ingredient to generate more.

\begin{proposition}
\label{new-chiral-unf}
Fix $p, r \geq 2$ and consider integers $a$ and $c$ such that $1 \leq a < p$, $1 \leq c < r$, and $p / \gcd(a,p) = r / \gcd(c,r)$, there is an unfaithful rotary maniplex $\cM$ of type $\{p, 2, r\}$ with rotation group
\[ [p, 2, r]^+ / (\s_1^a = \s_3^c). \]
Furthermore, $\cM$ is chiral if and only if $a \neq p/2$.
\end{proposition}

\begin{proof}
To show that the given rotation group $\G$ defines a rotary maniplex of type $\{p, 2, r\}$, we need only show that the generators $\s_i$ all have the prescribed order. Let us define permutations on the set $S$ defined as the quotient of $\mathbb Z_p \times \mathbb Z_2 \times \mathbb Z_r$ by the identification that $(x+ a, y, z) \equiv (x, y, z-c)$ for all $x$, $y$, and $z$. The fact that $p / \gcd(a,p) = r / \gcd(c,r)$ implies that the equivalence class of $(x,y,z)$ is
\[ \{(x + ka, y, z+kc) : k \in \mathbb Z \}. \]
We define
\[ (x,y,z) s_1 = (x + (-1)^y, y, z) \]
\[ (x,y,z) s_2 = (x, y+1, z) \]
\[ (x, y, z) s_3 = (x, y, z+(-1)^{y+1}). \]
Since none of these permutations affect both the first and the third coordinate, it is easy to see that they respect the equivalence classes and so really are permutations of $S$. Then it is clear that
\[ s_1^p = s_2^2 = s_3^r = (s_1 s_2)^2 = (s_2 s_3)^2 = (s_1 s_2 s_3)^2 = 1, \; s_1^a = s_3^c.\]
Thus there is a homomorphism from $\G = \langle \s_1, \s_2, \s_3 \rangle$ to $\langle s_1, s_2, s_3 \rangle$ sending each $\s_i$ to $s_i$. Furthermore, it is clear that $s_1$ has order $p$, $s_2$ has order 2, and $s_3$ has order $r$, by considering the action of each on $(0, 0, 0)$. So $\G$ is the rotation group of a rotary polytope $\cM$ of type $\{p, 2, r\}$. By \cref{char-of-H}, $\cM$ is unfaithful since $\s_1^a = \s_3^c$. 

Finally, $\cM$ is regular if and only if there is a group automorphism that inverts $\s_1$ while fixing $\s_3$ and $\s_1 \s_2 \s_3$. If there is such an automorphism, then the relation $\s_1^a = \s_3^c$ implies $\s_1^{-a} = \s_3^c$ so that $\s_1^a = \s_1^{-a}$, meaning that $\s_1^{2a} = 1$; this implies that $a = p/2$. 
Conversely, if $a=p/2$ then $\s_1^{2a}= 1$ and $\s_1^{-a}=\s_1^a =\s_3^c$. Notice that $(\s_1^2 \s_2)^2 = \s_1 (\s_1 \s_2)^2 \s_2 \s_1 \s_2 = (\s_1 \s_2)^2 =1$. Since $(\s_1^{-1}, \s_1^2\s_2, \s_3)$ satisfy the defining relations of $\G$, there is a group homomorphism $\varphi$ mapping $(\s_1,\s_2,\s_3)$ to $(\s_1^{-1}, \s_1^2\s_2, \s_3)$, and since this is a generating triple, $\varphi$ is an automorphism. Notice that $\varphi$ fixes $\s_1 \s_2 \s_3$, so we have proven that $\cM$ is regular.
\end{proof}

\begin{corollary}
\label{simple-chiral-unf}
For each $p \geq 2$ and $1 \leq c \leq p-1$ with $\gcd(p,c) = 1$, there is an unfaithful orientable rotary maniplex $\cQ(p,c)$ of type $\{p,2,p\}$ with rotation group
\[ [p, 2, p]^+ / (\s_1 = \s_3^c). \] 
This group is dihedral of order $2p$. 
Furthermore, $\cQ(p,c)$ is chiral if and only if $p > 2$.
\end{corollary}

\begin{proof}
This follows from \cref{new-chiral-unf} along with the observation that, since $\s_1 = \s_3^c$, the group is generated by $\s_2$ and $\s_3$, giving a dihedral group of order $2p$.
\end{proof}

\begin{figure}
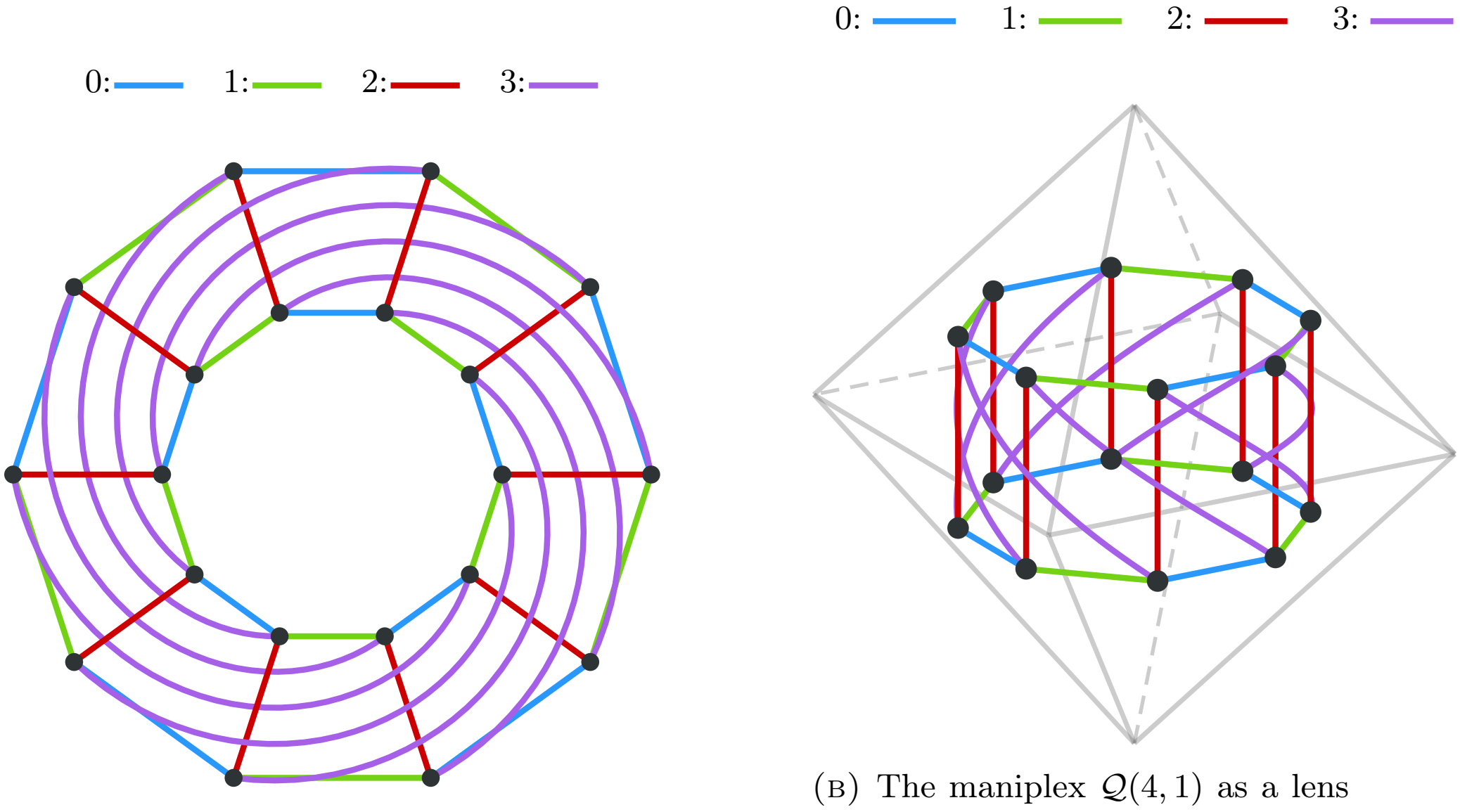

\begin{subfigure}{0.4\textwidth}
\lensPlexFlat{5}{2} 
\caption{The maniplex $\mathcal{Q}(5,3)$}
\label{fig:lensplexflat}
\end{subfigure}
\hfill
\begin{subfigure}{0.4\textwidth}
\lensPlex{4}{1}[-15] \caption{The maniplex $\mathcal{Q}(4,1)$ as a lens space}
\label{fig:lensplex}
\end{subfigure}
\caption{Examples of the maniplexes $\cQ(p,c)$}
\end{figure}

Note that if we set $c'$ such that $cc' \equiv 1$ (mod $p$), then $\s_1^{c'} = \s_3$, which implies that $\cQ(p,c)$ has a single facet: 
the $p$-gonal dihedron $\{p,2\}$. This can be thought of as an embedding of a $p$-gon on the equator of a 2-sphere. 
We can construct a triangulation of $\{p,2\}$ by adding one additional vertex at each pole, and then dividing the sphere into triangles by joining each vertex of the $p$-gon with each of the poles. To get a topological realization of $\cQ(p,c)$ we can think of this 2-sphere as the boundary of a 3-ball, and then identifying each triangle in the north hemisphere with the triangle we get by reflecting in the equator and rotating $2\pi c'/p$ around the axis (that is, the distance corresponding to $c'$ triangles). This tells us that the lens space $L(p,c')$ is a topological realization of $\cQ(p,c)$ (see~\cite[Sect. 60]{seifert1980topology}).
Notice that, even though the lens spaces $L(p,c')$ and $L(p,c)$ are always homeomorphic (this is a consequence of $cc'\equiv 1$ (mod $p$), see~\cite{Reidemeister}), the corresponding maniplexes $\cQ(p,c)$ and $\cQ(p,c')$ are isomorphic  only if $c'=\pm c$.

In \cref{fig:lensplexflat} we see the maniplex $\cQ(5,3)$, while in \cref{fig:lensplex} we see $\cQ(4,1)$ represented as the lens space $L(4,1)$.

Now let us show how we can build many unfaithful cyclic covers from an initial seed.

\begin{proposition}
\label{prop:chiral-unf-mix-gen}
Let $\cM$ be an orientable 
rotary maniplex of type $\{p, q, r\}$ and let $\cQ$ be an unfaithful orientable rotary maniplex of type $\{p', q', r'\}$. Let $\aut^+(\cQ) = \langle \beta_1, \beta_2, \beta_3 \rangle$, and suppose that $\beta_1^a = \beta_3^c$ for some $1 \leq a < p'$ and $1 \leq c < r'$. Suppose that $p$ is coprime with $p'$ and that $r$ is coprime with $r'$. Then $\cM \mix \cQ$ is an unfaithful maniplex with rotation group
$\langle \s_1, \s_2, \s_3 \rangle$ satisfying $\s_1^{ap} = \s_3^{mr}$ for some $m$. Furthermore, if $a < p'/2$, then $\cM \mix \cQ$ is chiral.
\end{proposition}
\begin{proof}
Let $\aut^+(\cM) = \gen{\alpha_1, \alpha_2, \alpha_3}$ and $\aut^+(\cQ) = \gen{\beta_1, \beta_2, \beta_3}$, so that \[\aut^+(\cM \mix \cQ) = \langle \s_1, \s_2, \s_3 \rangle \leq \aut^+(\cM) \times \aut^+(\cQ),\] with $\s_i = (\alpha_i, \beta_i)$. Now, for every $m$ we have 
\[ \alpha_1^{ap} = \alpha_3^{m r}, \]
and for every $t$ we have
\[ \beta_1^{ap} = \beta_3^{cp + tr'}. \]
Since $r$ and $r'$ are coprime, there exist $m$ and $t$ such that $cp + tr' = m r$. For that choice of $m$ and $t$ we have
\[ \s_1^{ap} = (\alpha_1^{ap}, \beta_1^{ap}) = (\alpha_3^{mr}, \beta_3^{cp + tr'}) = (\alpha_3^{m r}, \beta_3^{m r}) = \s_3^{mr}. \]
Now, the order of $\s_1$ is $\lcm(p,p')=pp'$ and the order of $\s_3$ is $rr'$, so that the relation $\s_1^{ap} = \s_3^{mr}$ is non-trivial and causes the mix to be unfaithful by \cref{thm:unfaithful-chiral}. Finally, if $a < p'/2$, then $ap < p p'/2$ and the mix is chiral by \cref{cor:cyc-cover-is-chiral}. 
\end{proof}

Note that the quotient of $\cM \mix \cQ$ by the cyclic normal subgroup $\langle \s_1^{ap} \rangle$ may not be $\cM$. Indeed, the mix could, in principle, have $\aut^+(\cM) \mix \aut^+(\cQ)$ as its rotation group, so that the quotient by $\gen{\s_1^{ap}}$ could be $|\aut^+(\cQ)|/p'$ times as big as $|\aut^+(\cM)|$.

\begin{corollary}
\label{prop:chiral-unf-mix}
Let $\cM$ be an orientable rotary maniplex of type $\{p,q,r\}$, and suppose that $k$ is coprime to $p$ and $r$, with $k \geq 2$. Then for every $c$ coprime to $k$, $\cM \mix \cQ(k,c)$ is an unfaithful maniplex with rotation group $\langle \s_1, \s_2, \s_3 \rangle$ satisfying $\s_1^p = \s_3^{mk}$ for some $m$. The maniplex $\cM \mix \cQ(k,c)$ has either $k$ times or $2k$ times as many flags as $\cM$. Furthermore,  if $k > 2$ then $\cM \mix \cQ(k,c)$ is chiral. If $k = 2$, then $\cM \mix \cQ(k,c)$ is regular if $\cM$ is regular and might be regular or chiral otherwise.
\end{corollary}

\begin{proof}
Let $\cN = \cM \mix \cQ(k,c)$. Then \cref{prop:chiral-unf-mix-gen} proves that $\cN$ is an unfaithful maniplex satisfying $\s_1^p = \s_3^{mk}$, and that $\cN$ is chiral if $k > 2$.

Since the mix of the groups $\aut^+(\cM)$ and $\aut^+(\cQ(k,c))$ is a subgroup of their direct product, and $|\aut^+(\cQ(k,c))| = 2k$ by \cref{simple-chiral-unf}, the resulting group has size at most $2k$ times the size of $\aut^+(\cM)$. On the other hand, since the order of $\s_1$ is $pk$ and the order of $\alpha_1$ is $p$, the mix is at least a $k$-fold cover.

If $k = 2$ and $\cM$ is regular, then so is $\cM \mix \cQ(2,1)$ (being the mix of two regular maniplexes). Otherwise, if $k = 2$ and $\cM$ is chiral, the mix may be regular or chiral (see \cref{ex:chiral-double-covers,ex:regular-mix}).
\end{proof}

\begin{example}
\label{ex:chiral-double-covers}
Let $\cM = \{2,q,2\}$ with $q$ even, and pick $k \geq 3$ and odd. Consider $\cM \mix \cQ(k,c)$, where $\gcd(c,k) = 1$. If we let
\[ \G = [2k, q, 2k]^+ / (\s_1^2 = \s_3^{2c}), \]
then inspection of the presentation shows that $\G$ covers
$\aut^+(\cM)$ and $\aut^+(\cQ(k,c))$, and so it covers their mix. In particular, the generators of $\G$ really have orders $2k$, $q$, and $2k$, respectively. Now, the relation $\s_1^2 = \s_3^{2c}$ means that $\langle \s_1^2 \rangle$ is a normal subgroup of order $k$, and the quotient of $\G$ by $\langle \s_1^2 \rangle$ is precisely $[2,q,2]^+$. Thus
\[ |\G| = k \cdot |[2,q,2]^+| = 4qk. \]
On the other hand, the mix of $\aut^+(\cM)$ with $\aut^+(\cQ(k,c))$ is at least a $k$-fold cover, so it follows that $\G$ is precisely the mix.

We can produce many more unfaithful chiral maniplexes in similar ways, by picking $\cM$ to be some other small base maniplex (such as $\{p,2,r\}$). 
\end{example}

\begin{example}\label{ex:regular-mix}
\cref{prop:chiral-unf-mix} leaves open the possibility that $\cM \mix \cQ(2,1)$ may be regular when $\cM$ is chiral. Using the data
on chiral $4$-maniplexes with up to 1000 flags from \cite{maniplex-data} (see also \cite{r4m-census}), we tested every mix $\cM \mix \cQ(2,1)$ where $\cM$ is chiral of type $\{p,q,r\}$ with $p$ and $r$ odd. In every case, the mix was chiral. Indeed, note that if $\cM \mix \cQ(2,1)$ is regular, then it must cover the smallest regular cover $\mathcal{R}$ of $\cM$. Furthermore, $\mathcal{R}$ has type $\{p,q,r\}$ while $\cM \mix \cQ(2,1)$ has type $\{2p,q,2r\}$ or $\{2p,2q,2r\}$, so that $\cM \mix \cQ(2,1)$ cannot be equal to $\mathcal{R}$. Since $\cM \mix \cQ(2,1)$ has at most 4 times as many flags as $\cM$, the mix can only be regular if it has precisely 4 times as many flags, and then $\mathcal{R}$ must have twice as many flags as $\cM$. This implies that the chirality group (see \cref{sec:1-facet}) of $\cM$ has order 2, a strong restriction.
This alone is not enough; for example, there is a chiral $4$-polytope $\cM$ of type $\{3,8,3\}$ with $1152$ flags and a chirality group of size 2, but $\cM \mix \cQ(2,1)$ has order $2304$ and is chiral. 
\end{example}

Though every regular unfaithful 4-maniplex of type $\{p,q,r\}$ with $\s_1^a = \s_3^c$ must have $a = p/2$ and $c = r/2$, there are also unfaithful chiral double covers. (That is, where $\s_1^{p/2} = \s_3^{r/2}$ but no other such relation holds.)

\begin{proposition}
For each $k \geq 1$, there is an unfaithful chiral $4$-maniplex
of type $\{8k, 4, 8\}$ with automorphism group
\[ [8k, 4, 8]^+ / (\s_1^{4k} = \s_3^4, (\s_1 \s_2^{-1})^2, (\s_2 \s_3^{-1})^2, (\s_1 \s_3^{-1})^2 = \s_1^{2-2k}), \]
and $\langle \s_1 \rangle \cap \langle \s_3 \rangle = \langle \s_1^{4k} \rangle$ of order 2.
\end{proposition}

\begin{proof}
Let $\G$ be the given group, and let us write $R$ for the set of relations, so that $\G = [8k, 4, 8]^+ / R$. We will first show that the generators of $\G$ have the prescribed orders. First, note that $\G$ covers $[8k, 2, 8]^+ / R$.
Since $\s_2$ has order 2, the relations $(\s_1 \s_2^{-1})^2 = (\s_2 \s_3^{-1})^2 = 1$ are consequences of the relations $(\s_1 \s_2)^2 = (\s_2^{-1} \s_3^{-1})^2 = 1$ that hold in $[8k, 2, 8]^+$, and so the relations are superfluous and can be removed. 

Now, we have
\[ \s_3 \s_1 = (\s_1 \s_2)^2 \s_3 \s_1 (\s_2 \s_3)^2 = (\s_1 \s_2) (\s_2 \s_3) = \s_1 \s_3, \]
with the last equality following since $\s_2$ has order 2. So $\s_1$ commutes with $\s_3$, meaning that the relation $(\s_1 \s_3^{-1})^2 = \s_1^{2-2k}$ implies $\s_1^2 \s_3^{-2} = \s_1^{2-2k}$; thus $\s_1^{2k} = \s_3^2$. So this quotient is
\[ [8k, 2, 8]^+ / (\s_1^{2k} = \s_3^2), \]
which is one of the groups described in \cref{new-chiral-unf}.
This shows that $\s_1$ has order $8k$ in $\G$ and $\s_3$ has order $8$.

The group $\G$ also covers
\[ [2, 4, 4]^+ / ((\s_1 \s_2^{-1})^2, (\s_2 \s_3^{-1})^2, (\s_1 \s_3^{-1})^2 = \s_1^{2-2k}). \]
This can be checked in GAP to see that $\s_2$ has order 4 in this quotient, and thus order 4 in $\G$. 

It follows that $\G$ is the rotation group of a rotary $4$-maniplex $\cM$ of type $\{8k, 4, 8\}$, and it is unfaithful since $\s_1^{4k} = \s_3^4$. Furthermore, note that $\s_1^{2k} \neq \s_3^{\pm 2}$, since otherwise, there could not be a quotient of type $\{2, 4, 4\}$ as demonstrated above. Thus, $\cM$ is an unfaithful double cover. 

It remains to show that $\cM$ is chiral.
First, note that 
\begin{equation}\label{eq:2com3}
    \s_2^2 \s_3 = \s_2 \s_3^{-1} \s_2^{-1} = \s_3 \s_2^{-2} = \s_3 \s_2^2,
\end{equation} 
so $\s_3$ and $\s_2^2$ commute. Now, if $\cM$ is regular, then there is a group automorphism that fixes $\s_1$ and inverts $\s_3$. Applying this to the last defining relation gives us that $(\s_1 \s_3)^2 = \s_1^{2-2k} = (\s_1 \s_3^{-1})^2$, and so $\s_3^{-1} \s_1 \s_3^{-1} = \s_3 \s_1 \s_3$, from which it follows that $\s_3^{-2} \s_1 = \s_1 \s_3^2$. Then
\[ \s_1 \s_3^{-2} = \s_3^2 \s_1 = \s_3 \s_1 \s_2^2 \s_3 = \s_1 \s_2^2 \s_3 \s_2^2 \s_3 = \s_1 \s_3^2, \]
where we have used the standard relation $\s_3 \s_1 = \s_1 \s_2^2 \s_3$ and \cref{eq:2com3}.
But this would give us $\s_3^4 = 1$, so $\cM$ must be chiral.
\end{proof}

\section{Unfaithful regular 2-facet maniplexes}
\label{sec:2-facet}

From \cref{thm:unfaithful-reg,thm:unfaithful-chiral}, we have seen that every unfaithful rotary 4-maniplex $\cM$ that is not a cyclic cover and that has more than one facet and vertex must be regular and must have two facets or two vertices (or both). They also satisfy an additional relation (see cases~\ref{case2}-\ref{case4} of \cref{thm:unfaithful-reg}). Let us first establish a simple structural result.

\begin{proposition}
Suppose that $\cM$ is an unfaithful regular $4$-maniplex of type $\{p,q,r\}$ with more than one facet and more than one vertex.
\begin{enumerate}
    \item If $(\rho_0 \rho_1)^{p/2} = \rho_3 (\rho_2 \rho_3)^{r/2}$, then $r \equiv 2$ (mod $4$).
    \item If $\rho_0 (\rho_0 \rho_1)^{p/2} = (\rho_2 \rho_3)^{r/2}$, then $p \equiv 2$ (mod $4$).
    \item If $\rho_0 (\rho_0 \rho_1)^{p/2} = \rho_3 (\rho_2 \rho_3)^{r/2}$, then $p,r \equiv 2$ (mod $4$).
\end{enumerate}
\end{proposition}

\begin{proof}
We showed in the proof of \cref{thm:unfaithful-reg} that in the first case, we have $(\rho_3 \rho_2)^{\frac{r}{2}+1} \in \langle \rho_0, \rho_1, \rho_2 \rangle$. Now, 
\[ \gcd\left(r, \frac{r}{2}+1\right) = \gcd\left(\frac{r}{2}+1, 2\right), \]
and so if $r$ is divisible by 4, then the greatest common divisor is 1 and thus $(\rho_3 \rho_2)^{\frac{r}{2}+1}$ is a generator for $\langle \rho_2 \rho_3 \rangle$. Thus in this case we have $\rho_2 \rho_3 \in \langle \rho_0, \rho_1, \rho_2 \rangle$, which would imply that there is only 1 facet, by \cref{has-one-face}. So we must have $r \equiv 2$ (mod 4). The proof of the remaining cases is similar.
\end{proof}

Next, we show that every regular $3$-maniplex $\cK$ admits at most one unfaithful $4$-maniplex in case \ref{case2} with facets isomorphic to $\cK$.

\begin{proposition}
Suppose $\cK$ is a regular $3$-maniplex of type $\{p,q\}$. If $\cM$ is an unfaithful regular $4$-maniplex in case \ref{case2} with facets isomorphic to $\cK$, then $\aut(\cK)$ admits a group automorphism that fixes $\rho_0$ and $\rho_1$ while sending $\rho_2$ to $(\rho_0 \rho_1)^{p/2} \rho_2 (\rho_0 \rho_1)^{p/2}$. Furthermore, such a maniplex $\cM$ is uniquely determined by $\cK$ and has type $\{p,q,r\}$, where $r = 2 |(\rho_2 (\rho_0 \rho_1)^{p/2})^2|$.
\end{proposition}

\begin{proof}
In the proof of \cref{thm:unfaithful-reg}, we showed that if $\cM$ is in case \ref{case2}, we have $(\rho_3 \rho_2)^{\frac{r}{2} + 1} = (\rho_0 \rho_1)^{p/2} \rho_2$. Taking both sides to the power of $-2$ gives us $(\rho_2 \rho_3)^2 = (\rho_2 (\rho_0 \rho_1)^{p/2})^2$, and so
\[ \rho_3 \rho_2 \rho_3 = (\rho_0 \rho_1)^{p/2} \rho_2 (\rho_0 \rho_1)^{p/2}. \]
Thus, in $\aut(\cM)$ we have that conjugation by $\rho_3$ fixes $\rho_0$ and $\rho_1$ while sending $\rho_2$ to $(\rho_0 \rho_1)^{p/2} \rho_2 (\rho_0 \rho_1)^{p/2}$. This shows that $\aut(\cK)$ admits such an automorphism, and since conjugation by $\rho_3$ induces this automorphism, $\cM$ is unique. Furthermore, we see that the order of $(\rho_2 \rho_3)^2$ is the order of $(\rho_2 (\rho_0 \rho_1)^{p/2})^2$, and since $r$ is even by \cref{thm:unfaithful-reg}, it follows that $r$ (the order of $\rho_2 \rho_3$) is twice the order of $(\rho_2 (\rho_0 \rho_1)^{p/2})^2$.
\end{proof}

A similar result (but for vertex-figures) holds for case \ref{case3}, and both results hold for \ref{case4}.

Now we will show some infinite families for each of the cases \ref{case2} through \ref{case4} 
of \cref{thm:unfaithful-reg}, starting with case \ref{case2}.

\begin{proposition}
\label{new-exceptional-family-1}
For each $k \geq 1$, the group
\[ [2k, 2, 2] /  (\rho_0 \rho_1)^{k} \rho_2 \]
is the automorphism group of an unfaithful non-orientable regular maniplex of type $\{2k, 2, 2\}$ with two facets and $8k$ flags.
\end{proposition}

\begin{proof}
This is the group of the trivial extension $\cM$ of the map $\mathbb P\{k\}$ (see \cite[Section 5]{paper1}), and so it has two facets each with $4k$ flags. The facets are non-orientable, so $\cM$ is as well. Finally, since $(\rho_0 \rho_1)^k = \rho_2$, that implies that $(\rho_0 \rho_1)^k \in \G_0 \cap \G_1 \cap \G_2 \cap \G_3$ so that $\cM$ is unfaithful. 
\end{proof}

Note that in the context of \cref{thm:unfaithful-reg}, the maniplex in \cref{new-exceptional-family-1} is case \ref{case2}. However, it is a bit unsatisfying -- though it does not have a single facet, it does have a single 2-face (since $\rho_2 \in \langle \rho_0, \rho_1, \rho_3 \rangle$), and the facets themselves are already unfaithful. Let us demonstrate another family of unfaithful maniplexes that have more than one face in each rank.

\begin{proposition}
\label{new-exceptional-family-2}
For each $k \geq 1$, the group
\[ [4k+2, 6, 6] / ( (\rho_1 \rho_2 \rho_1 \rho_0)^2, (\rho_3 \rho_1 \rho_2)^2, (\rho_0 \rho_1)^{2k+1} = \rho_3 (\rho_2 \rho_3)^3) \]
is the automorphism group of an unfaithful non-orientable regular maniplex of type $\{4k+2, 6, 6\}$ with $24(2k+1)$ flags, and with more than one face in each rank.
\end{proposition}

\begin{proof}
Let $\G$ be the given group. First, note that $\G$ covers the group
\[ [4k+2, 2, 2] / ( (\rho_1 \rho_2 \rho_1 \rho_0)^2, (\rho_3 \rho_1 \rho_2)^2, (\rho_0 \rho_1)^{2k+1} = \rho_3 (\rho_2 \rho_3)^3). \]
In this group, $\rho_2$ and $\rho_3$ are central, and so the first relator reduces to $(\rho_1 \rho_1 \rho_0)^2 \rho_2^2 = \rho_0^2 = 1$. Similarly, the second relator reduces to 1. So we may discard these relators without affecting the group. The last relation reduces to $(\rho_0 \rho_1)^{2k+1} = \rho_2$. So we end up with
\[ [4k+2, 2, 2] / (\rho_0 \rho_1)^{2k+1} \rho_2. \]
This again is the trivial extension of the maniplex $\mathbb P\{2k+1\}$, and in particular, this shows that in $\G$, the order of $\rho_0 \rho_1$ really is $4k+2$.

Now, note that the relation $(\rho_1 \rho_2 \rho_1 \rho_0)^2 = 1$ implies that $\rho_2$ commutes with $\rho_1 \rho_0 \rho_1$. Since it also commutes with $\rho_0$, it must therefore commute with $(\rho_0 \rho_1)^2$. Then $\langle (\rho_0 \rho_1)^2 \rangle$ is normal, since $\rho_2$ and $\rho_3$ commute with $(\rho_0 \rho_1)^2$ and $\rho_0$ and $\rho_1$ invert it. This normal subgroup has order $2k+1$, and the quotient by this subgroup is the group with presentation
\[ [2, 6, 6] / ( (\rho_1 \rho_2 \rho_1 \rho_0)^2, (\rho_3 \rho_1 \rho_2)^2, \rho_0 \rho_1 = \rho_3 (\rho_2 \rho_3)^3).\]
It can be checked computationally that this group has order 24 and that the orders of $\rho_1 \rho_2$ and $\rho_2 \rho_3$ are both 6. It follows that $\G$ has order $24(2k+1)$ and that the order of each $\rho_i \rho_{i+1}$ is as prescribed. Furthermore, clearly $\cM$ is non-orientable since the last relation is odd, and it is unfaithful by case \ref{case2} of \cref{thm:unfaithful-reg}. 

It remains to show that the number of faces in each rank is greater than 1, for which it suffices to show that $|\G_i| < 24(2k+1)$ for $0 \leq i \leq 3$. To start,
\[ |\G_2| = |\langle \rho_0, \rho_1, \rho_3 \rangle| = |D_{4k+2} \times C_2| = 8(2k+1) < 24(2k+1)\]
and
\[ |\G_1| = |\langle \rho_0, \rho_2, \rho_3 \rangle| = |C_2 \times D_6| = 24 < 24(2k+1). \]
Now $\G_0$ is a quotient (not necessarily proper) of
\[ [6,6] / (\rho_2 \rho_0 \rho_1)^2, \]
which can be checked to have order 24 computationally. 

It remains to consider $\G_3$. First, note that the relation $(\rho_3 \rho_1 \rho_2)^2 = 1$ implies that $\rho_3 \rho_2 \rho_3 = \rho_1 \rho_2 \rho_1$. Then 
\[ (\rho_2 \rho_3)^2 \rho_2 = (\rho_2 \rho_1)^2 \rho_2 \]
so that $\rho_3 (\rho_2 \rho_3)^3 = (\rho_2 \rho_1)^3 \rho_1$ (where here we used the fact that $\rho_2 \rho_3$ has order 6). Thus the relations of $\G$ imply that
\[ (\rho_0 \rho_1)^{2k+1} = \rho_3 (\rho_2 \rho_3)^3 = (\rho_2 \rho_1)^3 \rho_1. \]
Now, we see that $\G_3$ must be a quotient of
\[ [4k+2, 6] / ((\rho_1 \rho_2 \rho_1 \rho_0)^2, (\rho_0 \rho_1)^{2k+1} = (\rho_1 \rho_2)^3 \rho_1).\]
If we forget the last relation for a moment, we get a group
\[ [4k+2, 6] / (\rho_1 \rho_2 \rho_1 \rho_0)^2, \]
which is shown in \cite[Lemma 6.2]{tight} to be the automorphism group of a polyhedron, with group order $24(2k+1)$. Adding the relation $(\rho_0 \rho_1)^{2k+1} = (\rho_1 \rho_2)^3 \rho_1$ violates the intersection condition for polyhedra, that
\[ \langle \rho_0, \rho_1 \rangle \cap \langle \rho_1, \rho_2 \rangle = \langle \rho_1 \rangle, \]
(see \cite[Proposition 2B10]{arp}), and so the result can no longer be a polyhedron of type $\{4k+2, 6\}$. Thus the group $\G_3$ is a proper quotient of the group just described above, and thus has order less than $24(2k+1)$. 
\end{proof}

Note that case \ref{case3} of \cref{thm:unfaithful-reg} is the dual of case \ref{case2}. So let us move on to case \ref{case4}.

\begin{proposition}
\label{exceptional-family-1}
For every odd $k \geq 3$, there is an orientable regular unfaithful maniplex $\cM$ of type $\{2k, k, 2\}$ with group
\[ [2k, k, 2] / ((\rho_0 \rho_1)^k \rho_0 = \rho_2), \]
and $\cM$ has $2$ facets and $8k$ flags.
\end{proposition}

\begin{proof}
$\cM$ is the trivial extension of $\mathbb{T}\{k\}$ (see \cite[Section 5]{paper1}), so it has two facets each with $4k$ flags. This is unfaithful by case \ref{case4} of \cref{thm:unfaithful-reg}. \end{proof}

As with \cref{new-exceptional-family-1}, the maniplexes produced in \cref{exceptional-family-1} have only one 2-face. Let us build another family of unfaithful maniplexes in case \ref{case4} that have more than 1 face in each rank.

\begin{proposition}
\label{exceptional-family-2}
For every odd $k \geq 3$, there is an orientable regular unfaithful maniplex $\cM$ of type $\{2k, k, 2k\}$ with automorphism group
\[ [2k, k, 2k] / (\rho_0 \rho_1 \rho_2 \rho_3)^2, \]
and with $8k^2$ flags, $2$ facets, $2$ vertices, $k$ $2$-faces, and $k$ edges.
\end{proposition}

\begin{proof}
Let $\G$ be the given group, and let $\Lambda$ be the group of \cref{exceptional-family-1}. Note that $\rho_3$ is central in $\Lambda$, so
\[ (\rho_0 \rho_1 \rho_2 \rho_3)^2 = (\rho_0 \rho_1 \rho_2)^2 = (\rho_0 \rho_1 (\rho_0 \rho_1)^k \rho_0)^2 = 1. \]
It follows that $\G$ covers $\Lambda$. Similarly, $\G$ covers $\Lambda^\delta$, the dual of $\Lambda$, which has group
\[ [2, k, 2k] / ((\rho_3 \rho_2)^k \rho_3 = \rho_1). \]
It follows that the order of each $\rho_i \rho_{i+1}$ (in $\G$) is as prescribed, and $\G$ is the automorphism group of a regular maniplex of type $\{2k, k, 2k\}$. It remains to show that $\cM$ is unfaithful and has the given size and number of vertices and facets. 

Let us show that $\gen{(\rho_2 \rho_3)^2}$ is normal, for which it suffices to show that $\rho_1$ normalizes $(\rho_2 \rho_3)^2$, since the other generators clearly normalize it already. Noting that the relation $(\rhos{0123})^2 = 1$ implies that $\rhos{123} = \rhos{03210}$, we get:
\begin{align*}
\rhos{123}\;\rhos{231} &= \rhos{03210}\;\rhos{231} \\
&= \rhos{032}\;\rhos{123}\;\rhos{01} \\
&= \rhos{032}\;\rhos{03210}\;\rhos{01} \\
&= (\rhos{32})^2.
\end{align*}
Thus $\gen{(\rhos{23})^2}$ is normal. Furthermore, since we already established that the order of $\rhos{23}$ is $2k$, this normal subgroup has order $k$. Since the quotient has order $8k$ by \cref{exceptional-family-1}, it follows that $\G$ has order $8k^2$. 

Next, we claim that $\G = \Lambda \mix \Lambda^\delta$. First we consider their comix $\Lambda \comix \Lambda^\delta$, which has group
\[ [2, k, 2] / ((\rho_0 \rho_1)^k \rho_0 = \rho_2, (\rho_3 \rho_2)^k \rho_3 = \rho_1). \]
Note that in this group, $\rho_0$ and $\rho_3$ are central, and so both extra relations become $\rho_1 \rho_2 = 1$. Thus the group collapses to $[2,1,2] \cong C_2^3$ of order $8$. It follows that $\Lambda \mix \Lambda^\delta$ has order $(8k)(8k) / 8 = 8k^2$, and since $\G$ covers $\Lambda$ and $\Lambda^\delta$ and has the same order, it must be the mix. 

Now we note that the relation $\rho_0 (\rho_0 \rho_1)^k = \rho_3 (\rho_2 \rho_3)^k$ holds in both $\Lambda$ and $\Lambda^\delta$, and thus it must hold in their mix $\G$. Then by \cref{thm:unfaithful-reg}, the maniplex with this automorphism group is unfaithful, and it has at most 2 facets and at most 2 vertices. If it had 1 facet or vertex, then so would its quotients, but $\Lambda$ yields a maniplex with 2 facets and $\Lambda^\delta$ yields one with 2 vertices. 

Finally, the number of $2$-faces is the index of $\G_2$ in $\G$, and the number of edges is the index of $\G_1$. We have
\[ \G_2 = \langle \rho_0, \rho_1, \rho_3 \rangle \cong D_{2k} \times C_2, \]
a group of order $8k$, so there are $k$ $2$-faces. Similarly, there are $k$ edges. 
\end{proof}

\begin{example}
There are non-orientable regular maniplexes in case \ref{case4} with two facets and vertices, though they are much rarer than orientable ones. Indeed, of the $272\,138$ non-orientable unfaithful $4$-maniplexes with up to 5000 flags \cite{maniplex-data}, only 21 of them have two facets, two vertices, and satisfy the relation $\rho_0 (\rho_0 \rho_1)^{p/2} = \rho_3 (\rho_2 \rho_3)^{r/2}$. The smallest one has 240 flags, with group
\[ [6,5,6] / ((\rho_2 \rho_3)^2 (\rho_1 \rho_0)^2 \rho_3 \rho_1 \rho_2 \rho_3, ~\rho_3 (\rho_0 \rho_1 \rho_2)^2 \rho_3 \rho_2 \rho_1 \rho_2). \]
\end{example}

\section{Rotary 1-facet maniplexes}
\label{sec:1-facet}

In this section we will develop some results regarding rotary maniplexes with a single facet, which are always unfaithful (see \cref{one-face}). This topic was first studied in \cite{PellicerWilson_2021_RotaryOneFacet}, where rank $4$ rotary maniplexes with one facet are characterized. However, the potential chirality of these $4$-maniplexes is not explored there. We will thus focus on chiral maniplexes with one facet and prove most of our results for arbitrary rank $n \geq 4$. Analogous results for one-vertex chiral maniplexes follow by duality.

In fact, one-facet regular $4$-maniplexes are easy to characterize. 
In such a maniplex with automorphism group $\gen{\rho_0, \ldots, \rho_3}$, we have $\rho_3 \in \langle \rho_0, \rho_1, \rho_2 \rangle$. In other words, we can identify $\rho_3$ with an involution of the facet subgroup $\langle \rho_0, \rho_1, \rho_2 \rangle$ that commutes with $\rho_0$ and $\rho_1$. Furthermore, $\rho_3$ does not coincide with any of the generators $\rho_i$ with $i < 3$ since otherwise the maniplex would have multiple edges. 

Conversely, given a regular $3$-maniplex $\cM$, every such involution gives a regular $4$-maniplex with one facet isomorphic to $\cM$.

One particularly easy case is when $\cM$ has type $\{2k,q\}$. Then $(\rho_0 \rho_1)^k$ is an involution that commutes with $\rho_0$ and $\rho_1$, so $\cM$ has at least one one-facet extension. Note that this extension is necessarily non-orientable since it satisfies the odd relation $\rho_3 = (\rho_0 \rho_1)^k$.
See also \cite[Example 4.5]{PellicerWilson_2021_RotaryOneFacet}.

Constructing chiral one-facet extensions is more subtle, and so we will work closely with the connection group and its action on flags, rather than abstract groups. This will allow us to work with the \emph{chirality group} $\ch(\cM)$ of an orientable rotary maniplex $\cM$. The chirality group was originally introduced in \cite{BreDAzNed2006_ChiralityGroupChirality} (see also \cite{DAzJonSch2011_ConstructionsChiralPolytopes,Cun2012_MixingChiralPolytopes}), but we will use the (equivalent) definition given in \cite[Section 7]{MonPelWil2014_MixingMonodromyAbstract}. Recall that since $\cM$ is orientable, it admits a black-and-white coloring of its flags, where adjacent flags have different color (we may think of each chromatic class as one of the two possible orientations of $\cM$). We define the chirality group of $\cM$ as:
    \[\begin{aligned}
			\ch(\cM) 
			&= \{x \in \mon(\cM) : \Phi^{x} = \Phi \text{ for a given white flag } \Phi\} \\ 
			&= \{x \in \mon(\cM) : \Phi^{x} = \Phi \text{ for every white flag } \Phi\}. \\ 
		\end{aligned}
		\] 

Note that when $\cM$ is regular, its chirality group is trivial.

In what follows, if $\cM$ is an orientable rotary maniplex whose flags are colored black and white, we say that an element $w \in \mon(\cM)$ \emph{reverses orientation} or is \emph{orientation-reversing} if it sends white flags to black flags. 

\begin{definition}
\label{def:twister}
Let $\cM$ be an orientable rotary $n$-maniplex. We say an element $w \in \mon(\cM)$ is a \emph{twister} if it satisfies the following:
\begin{enumerate}
\item \label{item:twister_orientation} $w$ is orientation-reversing,
\item\label{item:twister_noChirality} $  w r_{i} \not \in \ch(\mathcal{M})$, for all $i \in \left\{ 0, \dots, n-1 \right\}$. 
\item \label{item:twister_square} $( w r_{i})^{2} \in \ch(\mathcal{M}) $ for all $i \in \{0,\ldots,n-2\}$.
\end{enumerate}
\end{definition}

In particular, if $\cM$ is regular, then this requires that $r_i w r_i = w^{-1}$ for $0 \leq i \leq n-2$. 

Since an $n$-maniplex is completely determined by the action of its connection group, in what follows we may write $(\mathcal{F};r_0, r_1, \ldots, r_{n-1})$ to refer to the maniplex with flag-set $\mathcal{F}$ and connection group $\langle r_0, r_1, \ldots, r_{n-1} \rangle$.

\begin{lemma}\label{lem:twister_ida}
	Let $\cM:= (\mathcal{F};r_0,r_1,\ldots,r_{n-1})$ be an orientable rotary $n$-maniplex and let $w \in \mon(\cM)$ be a \emph{twister}. Let $r_n$ be the permutation of $\mathcal{F}$ given by 
\begin{align}\label{eq:rn}
\Phi^{r_n} =
\begin{cases}
\Phi^w & \text{ if $w$ is white};   \\
\Phi^{w^{-1}} & \text{ if $w$ is black}.   
\end{cases}
\end{align}
 Then, $\cM[w] := (\mathcal{F};r_0,r_1,\ldots,r_n)$ is a rotary $(n+1)$-maniplex with a single facet isomorphic to $\cM$. Moreover, $\cM[w]$ is chiral if and only if $\cM$ is chiral or $w^2 \neq 1$. 
\end{lemma}

\begin{proof}
	First let us show that $\cM[w]$ is a maniplex. Clearly $r_{n}^{2} = 1$ and $r_{n}$ is fixed-point free, since $w$ reverses orientation. Now, let us show that $r_{i}r_{n}$ is also fixed-point free, for $i \in \left\{ 0, \dots, n-1 \right\}$. To see this, assume that $r_{i}r_{n}$ fixes a white flag $\Phi$, so that $ \Phi = \Phi^{r_{i} r_{n}} = \left( \Phi^{r_{i}} \right)^{w^{-1}} =  \Phi^{r_{i}w^{-1}}$. This implies that $r_{i} w^{-1} \in \ch(\cM)$, which in turn implies that $w r_{i} \in \ch(\cM)$ contradicting \ref{item:twister_noChirality}. 
	Similarly, if $r_{i}r_{n}$ fixes a black  flag $\Psi$, we can conclude $w r_{i}$ fixes $\Psi^{r_{i}}$, implying that $w r_{i} \in \ch(\cM)$.
    
	Let us now show that $(r_{n} r_{i})^{2} = 1$ for $i \in \left\{ 0, \dots, n-2 \right\}$. Let $\Phi$ be a white flag, and observe that
	\[
		\Phi^{r_{n} r_{i} r_{n} r_{i}} = 
		(\Phi^{w r_{i}})^{r_{n} r_{i}} = 
		\Phi^{(w r_{i})^{2}} = \Phi, 
	\]
	where the last equality holds because $(wr_{i})^{2} \in \ch(\cM)$. 
	It also follows from this fact that $(wr_{i})^{-2} = r_{i} w^{-1}r_{i} w^{-1} \in \ch(\cM)$, or equivalently, that $(w^{-1} r_{i})^{2}$ fixes every black flag. Hence, if $\Psi$ is a black flag,
	\[
		\Psi^{r_{n} r_{i} r_{n} r_{i}} = 
		(\Psi^{w^{-1} r_{i}})^{r_{n} r_{i}} = 
		\Psi^{(w^{-1} r_{i})^{2}} = \Psi.
	\]
    Therefore $(r_{n} r_{i})^{2} = 1$. This proves that $\cM[w]$ is a maniplex.  

	We will now show that $\cM[w]$ is rotary. Let $\left\{ \sigma_{i} : 1 \leq i \leq n-1 \right\}$  be the standard  generators of the rotation group $\aut^+(\cM)$ of $\cM$. Note that each $\sigma_i$ preserves the coloring and commutes with $\mon(\cM)$. Then, for $i \in \{1, \dots, n-1\}$ and a white flag $\Phi$ we have $(\Phi \sigma_i)^{r_n} = (\Phi \sigma_i)^{w} = \Phi^{w} \sigma_i = \Phi^{r_n} \sigma_i$. 
An analogous computation shows that $(\Psi \s_i)^{r_n} = \Psi^{r_n} \sigma_i$ for every black flag $\Psi$. 
	We have shown that $r_n$ commutes with $\aut^+(\cM)$ and thus $\aut^+(\cM) \leq \aut(\cM[w])$, which implies that $\cM[w]$ is either regular or it has two orbits on flags which are those of $\aut^+(\cM)$. That is, $\cM[w]$ is rotary. 
    
    If $\cM$ itself is chiral then $\cM[w]$ has no other choice but to be chiral (since regular maniplexes have regular facets). We will now show that if $\cM$ is regular and $w^2 \neq 1$, then $X(\cM[w])$ is nontrivial. 
    Consider the connection $w r_n$, and observe that if $\Phi$ is a white flag, then $\Phi^{w r_n} = \Phi^{w w^{-1}} = \Phi$. However, since $w^{2} \neq 1$, there must be a (black) flag $\Psi$, for which $\Psi \neq \Psi^{w^2} = \Psi^{w r_n}$, showing that $w r_n$ is a non-trivial element that fixes all the white flags. 
	We conclude that $wr_n \in X(\cM[w])$ and thus $\cM[w]$ is chiral.

    Finally if $\cM$ is regular and $w^2 = 1$, then $w = r_n$ by definition, and $r_n \in \mon(\cM)$, making $\cM[w]$ regular since all the automorphisms of $\cM$ already commute with $\mon(\cM)$.
\end{proof}

\begin{corollary}
If $w$ is a twister, then $X(\cM[w])$ contains $\langle X(\cM), wr_n \rangle$.
\end{corollary}

\begin{proof}
The fact that $X(\cM[w])$ contains $X(\cM)$ follows from \cite[Lemma 8]{tight-chiral-polytopes}, and the proof of \cref{lem:twister_ida} shows that $X(\cM[w])$ contains $wr_n$.
\end{proof}

Note that if $w^2 = 1$, then in fact $w r_n = 1$ as well since $r_n$ acts the same on white flags and black flags in this case. So in this case, all we can conclude is that $X(\cM[w])$ contains $X(\cM)$ and the two groups may be equal.

\begin{remark} 
A classical result in the theory of chiral polytopes is that the $(n-2)$-faces of a chiral $n$-polytope are orientable and regular \cite[Proposition 9]{SchWei1991_ChiralPolytopes}. This result is also true for maniplexes as a consequence of \cite[Proposition 2]{stg}. Let us illustrate more carefully what happens here. Consider a chiral $n$-maniplex $\cM$, and fix a flag $\Phi$. Then there is an automorphism $\tau$ of $\cM$ that sends $\Phi$ to $\Phi^{n-3,n-1}$. Now, let $F$ be the connected component containing $\Phi$ of the subgraph of $\cM$ induced by deleting all edges of colors $n-2$ and $n-1$. Since $r_{n-1}$ commutes with $\langle r_0, \ldots, r_{n-3} \rangle$, there is an isomorphism $\alpha$ between $F$ and some connected component $F'$ (which could be equal to $F$). Then $\tau \alpha$ commutes with $\langle r_0, \ldots, r_{n-3} \rangle$ and fixes $F$, and it sends $\Phi$ to $\Phi^{n-3}$; it follows that the $(n-2)$-maniplex $F$ is regular. In particular, if $\cM$ is chiral with chiral facets, then it cannot admit a twister.
\end{remark} 

The construction of \Cref{lem:twister_ida} produces rotary one-facet maniplexes. As it transpires, every rotary maniplex with one facet can be produced in this way.

\begin{theorem}
\label{lem:twisterregreso}
Let $\cM:=(\mathcal{F};r_0,\ldots,r_n)$ be an orientable rotary $(n+1)$-maniplex with a single facet $F$. Then there exists a twister $w \in \mon(F)$ such that $\cM$ is isomorphic to $F[w]$. 
\end{theorem}

\begin{proof}
    Let $\Phi$ be a white flag
of $\cM$, and let $w\in \mon(F)$ be such that $\Phi^{r_n} = \Phi^w$.
    Any other white flag of $\cM$ is of the form $\Phi \sigma$ for some $\sigma \in \aut^+(F)$.
    Then $(\Phi \sigma)^{r_n} = \Phi^{r_n} \sigma = \Phi^{w} \sigma = (\Phi \s)^{w}$. That is, $w$ and $r_n$ coincide in all the white flags, and since the $n$-neighbour of a white flag is a black flag, we have $\Psi^{r_n} = \Psi^{w^{-1}}$ for any black flag $\Psi$. That is, $r_n$ acts as $w$ on the white flags and as $w^{-1}$ on the black ones. Let us show that $w$ is a twister. Note that item \ref{item:twister_orientation} of \cref{def:twister} follows directly from the choice of $w$. The fact that $wr_{i} \not\in \ch(\mathcal{M})$ for $i \in \{0,\ldots,n-1\}$ follows from the fact that $r_n r_{i}$ is fixed-point free, while the fact that $(r_{n}r_{i})^{2}=1$ for $i \in \{0,\ldots,n-2\}$ implies that $(wr_{i})^{2} \in \ch(\mathcal{M})$.
\end{proof}

\begin{lemma}
Let $\cM$ be a rotary $n$-maniplex and let $w_1$ and $w_2$ be twisters for $\cM$. Then $\cM[w_1] \cong \cM[w_2]$ if and only if $\cM[w_1] = \cM[w_2]$ or $\cM$ is regular and $\cM[w_1] = \cM[w_2^{-1}]$.
\end{lemma}

\begin{proof}
Let $\mon(\cM[w_1]) = \langle r_0, \ldots, r_{n-1}, x_1\rangle$ and $\mon(\cM[w_2]) = \langle r_0, \ldots, r_{n-1}, x_2\rangle$. Let $\varphi \colon \cM[w_1] \to \cM[w_2]$ be an isomorphism. By definition, $\Phi^{r_i}\varphi = (\Phi\varphi)^{r_i}$ for $i \in \{0,\ldots,n-1\}$ and $\Phi^{x_1}\varphi = (\Phi\varphi)^{x_2}$. Now, suppose $\varphi$ maps white flags to white flags. Then, for a white flag $\Phi$ we have $\Phi^{w_1}\varphi = \Phi^{x_1}\varphi = (\Phi\varphi)^{x_2} = (\Phi\varphi)^{w_2} = \Phi^{w_2}\varphi$, which implies $\Phi^{w_1} = \Phi^{w_2}$ since $\varphi$ is bijective. Since $w_1$ and $w_2$ coincide in all white flags, we have $x_1 = x_2$ and thus $\cM[w_1] = \cM[w_1]$. If $\varphi$ maps white flags to black flags, then a similar computation shows $\Phi^{w_1}\varphi = (\Phi\varphi)^{w_2^{-1}}$ for every white flag. Therefore $\cM[w_1] = \cM[w_2^{-1}]$. In this case, $\varphi$ acts as an automorphism of $\cM$ that interchanges black and white flags, forcing $\cM$ to be regular.

For the converse, if $\cM[w_1] = \cM[w_2]$ then clearly $\cM[w_1] \cong \cM[w_2]$. If $\cM$ is regular and $\cM[w_1] = \cM[w_2^{-1}]$, then $\rho_0$ acts as an isomorphism between $\cM[w_1]$ and $\cM[w_2^{-1}]$. Indeed, we have $\Phi^{x_1}\rho_0 = (\Phi\rho_0)^{x_1} = (\Phi\rho_0)^{w_1^{-1}} = \Phi^{w_1^{-1}}\rho_0 = \Phi^{w_2}\rho_0 = \Phi^{x_2} \rho_0$ for every white flag $\Phi$.
\end{proof}

Suppose $\cM$ is regular and $w_1$  and $w_2$ are distinct twisters. Then $\cM[w_1] \cong \cM[w_2]$ if and only if $w_2 = w_1^{-1}$. In particular, if $\cM[w_1]$ is chiral, then $\cM[w_1]$ and $\cM[w_1^{-1}]$ are enantiomorphs, and are mapped isomorphically to each other by an orientation-reversing automorphism of $\cM$. 

By Lemma \ref{lem:twister_ida}, if $\cM$ is regular then $\cM[w_1]$ is chiral precisely when $w_1$ is non-involutory. In contrast, if $\cM$ is chiral then no conditions are given for the order of the extending twister. However, even then, we may always find a non-involutory twister $w_1'$ such that $\cM[w_1] \cong \cM[w_1']$.

\begin{lemma}
Let $\cM$ be an $n$-maniplex with a twister $w$. If $x \in \ch(\cM)$ then $xw$ is a twister. Moreover, if $w$ is an involution and $x$ is non-trivial, then $xw$ has order greater than $2$.
\end{lemma}

\begin{proof}
Clearly $xw$ is orientation-reversing. Let $\Phi$ be a white flag. Then for $i \in \{0,\ldots,n-1\}$ we have $\Phi^{xwr_i} = \Phi^{wr_i} \neq \Phi$, showing that $xwr_i \notin \ch(\cM)$. Finally, if $i \in \{0,\ldots,n-2\}$, then $\Phi^{(xwr_i)^2}= \Phi^{wr_ixwr_i} = \Phi^{(wr_i)xwr_i} = \Phi^{wr_iwr_i} = \Phi$, where the third and fourth equalities follow from the facts that $\Phi^{wr_i}$ is white and $(wr_i)^2 \in \ch(\cM)$, respectively. This shows that $(xwr_i)^2 \in \ch(\cM)$. We conclude that $xw$ is a twister. 

Now, suppose $w$ is an involution and $x$ is non-trivial. Then for a white flag $\Phi$ we have $\Phi^{xwxw} = \Phi^{wxw} = (\Phi^w)^{xw} \neq (\Phi^w)^{w} = \Phi$, where the inequality follows from the fact that $\Phi^w$ is black and $x$ fixes no black flag.
\end{proof}

\subsection{Relation to the twist operator}

When $\cM$ is an orientable regular $n$-maniplex with a non-involutory twister $w$, the construction of its chiral extension $\cM[w]$ is closely related to the {\em twist operator} defined in \cite{twistop}. The twist operator was devised with the intention of constructing chiral maniplexes from regular ones.  It takes an orientable rotary $n$-maniplex  $\cM$ and a special connection $x \in \mon(\cM)$, called a {\em sub-invertible} element, and produces a different rotary $n$-maniplex $T_x(\cM)$, called a {\em twist} of $\cM$, with the same set of facets of $\cM$. 
The result is often chiral. This operator is contingent on $\cM$ admitting this sub-invertible element, that is, an element $x \in \langle r_0r_1, r_1r_2, \ldots, r_{n-4}r_{n-3} \rangle$ such that $x^{r_i} = x^{-1}$ for all $i \in \{0,\ldots,n-2\}$.

For $n > 4$, it is not easy to check if an $n$-maniplex admits a sub-invertible element. In fact, at the time the paper \cite{twistop}
was written, no example of a $5$-maniplex with a sub-invertible element was known. Thus this limits the twist operator as a tool to produce chiral maniplexes of high ranks. However, if we stay in rank four, then the panorama is drastically different. Indeed, it follows from the definition that every power of $r_0r_1$ is sub-invertible in a $4$-maniplex  and, conversely, every sub-invertible element is a power of $r_0r_1$. 
This way, one can always construct a twist of an orientable $4$-maniplex. 

Consider now the following scenario. Let $\cM = (\cF; r_0,r_1,r_2)$ be an orientable regular $3$-maniplex that admits a regular one-facet extension $\hat{\cM}$. That is, there exists an element $r_3 \in \mon(\cM)$ such that $\hat\cM = (\cF;r_0,r_1,r_2,r_3)$ is a regular $4$-maniplex. Now, suppose that $\hat{\cM}$ admits a subinvertible element $x = (r_0r_1)^i$ that is not an involution. 
Then, one can see that the product $r_3x$ is a twister for $\cM$, and the extension $\cM[r_3x]$, which is chiral with one facet by construction, is in fact isomorphic to $T_x(\hat{\cM})$. That is, we have established the converse of \cite[Remark 5.3]{twistop}:

\begin{proposition}
Suppose $\hat{\cM}$ is an orientable regular one-facet $4$-maniplex and $x$ is a sub-invertible element. If the twist $T_x(\hat{\cM})$ is regular, then $x$ is an involution.
\end{proposition}

Thus we see that we have two ways to construct the chiral one-facet $4$-maniplex $T_x(\hat{\cM}) = \cM[r_3x]$ from $\cM$. We can do it all at once by using the twister $r_3x$ to extend $\cM$ to $\cM[r_3x]$ as detailed earlier in this section, or we can do it in two steps, by first extending $\cM$ to a regular one-facet $4$-maniplex $\hat{\cM}$, and then applying the twist operator to $\hat{\cM}$ with respect to $x$. Both techniques yield the same maniplex. This begs the question whether the same holds for all chiral one-facet $n$-maniplexes or, at the very least, for those of rank $4$ (we did make some assumptions about $\cM$ after all). As it transpires, the answer is negative even in rank $4$. Not every one-facet chiral $4$-maniplex is the twist of a regular $4$-maniplex. For instance, if $\cM$ is a $3$-maniplex that admits a twister $w$ but admits no orientable one-facet regular extension, then $\cM[x]$ is not a twist of a regular $4$-maniplex. The smallest example of such a $3$-maniplex has $96$ flags, and is described below. 

\begin{example}
\label{ex:MK}
Let $\cM$ be the regular $3$-maniplex of type $\{3,8\}$ with connection group
\[
\langle r_0, r_1, r_2 \mid r_0^2 = r_1^2 = r_2^2 = (r_0r_1)^3 = (r_1r_2)^8 = (r_0r_2)^2 = (r_0r_2(r_1r_2)^2r_0r_1)^2=1. \rangle
\]

We may see $\cM$ as the dual of the unique regular embedding of the M\"{o}bius-Kantor graph $\textrm{GP}(8,3)$ on the double torus (see \cite[Figure 3.6c]{CoxMos}). As such, the action of $\aut(\cM)$ on the facets of $\cM$ is isomorphic to the action of the automorphism group of the M\"{o}bius-Kantor graph on its vertices. If $\cM$ can be extended to a regular one-facet maniplex by appending a new generator $r_3$ to the generating set of its connection group, then such an $r_3$ must match the facets of $\cM$ two-by-two. Further, such matching must be invariant under the action of $\aut(\cM)$, which means that it corresponds to a block system of $\aut(\textrm{GP}(8,3))$ with blocks of size two. Since $\textrm{GP}(8,3)$ admits only one such block system, where the blocks are pairs of antipodal vertices, we see that $r_3$ has to match each facet of $\cM$ to its 'antipodal' facet. The facets of $\cM$ are $6$-cycles of alternating colors $0$ and $1$, and since $r_3$ must connect black flags to white flags if we want the extension to be orientable, we see that there are only three possibilities for the image of a flag $\Phi$ under $r_3$. One can easily check by hand that none of these three options are feasible. Alternatively, one can simply verify this by using a computer algebra system, such as in the following example session in the GAP package RAMP \cite{RAMP,GAP}:
\begin{verbatim}
gap> M := ReflexibleManiplex([3,8], "(r0 r2 (r1 r2)^2 r0 r1)^2");;
gap> g := ConnectionGroup(M);; r0 := g.1;; r1 := g.2;; r2 := g.3;;
gap> r3s := Filtered(Centralizer(g, Subgroup(g, [r0, r1])), x -> 
Order(x) = 2);;
gap> Size(r3s);
1
gap> r3 := r3s[1];;
gap> M2 := Maniplex(Group(r0,r1,r2,r3));
4-maniplex with 96 flags
gap> IsOrientable(M2);
false
\end{verbatim}
\end{example}

\color{black}

\subsection{Previous work on one-facet extensions}

In \cite{PellicerWilson_2021_RotaryOneFacet}, Pellicer and Wilson define a way to construct rotary $4$-maniplexes with one facet by extending rotary maps, and they show that all rotary one-facet $4$-maniplexes can be obtained in this way. Their construction takes as an input a rotary map $\cM$ and
an involutory automorphism $\tau$ of $\cM$ such that $(\tau\s_1)^2=1$,
and returns a rotary $4$-maniplex $(\cM,\tau)$ whose unique facet is isomorphic to $\cM$. Clearly, $(\cM,\tau)$ can only be chiral if $\cM$ is orientable. In the particular case when $\cM$ is orientable and regular, sufficient conditions for $(\cM,\tau)$ to be regular are given, but the potential chirality of $(\cM,\tau)$ is not discussed. However, we know that some orientable regular maps have chiral one-facet extensions. Indeed, \cref{lem:twister_ida} shows that the sufficient conditions for the regularity (reflexibility) of $(\cM,\tau)$ given in \cite[Theorem 3.1]{PellicerWilson_2021_RotaryOneFacet} are, in fact, also necessary, and thus they have a characterization of chiral one-facet $4$-maniplexes with a regular facet. Below, we will give a quick description of how Pellicer and Wilson extend regular orientable maps to rotary $4$-maniplexes.
The details of the construction of $(\cM,\tau)$ are very well explained in \cite{PellicerWilson_2021_RotaryOneFacet}. We will be using terminology and notation that is more compatible with the rest of this paper (and might differ from the notation of the source material).

 Let us start by considering an orientable regular map  $\cM = (\cF;r_0,r_1,r_2)$ with base flag $\Phi$. Let $W$ and $B$ denote the sets of white and black flags of $\cM$, respectively, and suppose that the base flag $\Phi$ is white. Let $\tau \in \aut^+(\cM)$ be an involutory automorphism such that $(\tau\s_1)^2=1$. In \cite[Theorem 3.1]{PellicerWilson_2021_RotaryOneFacet}, they construct the extension $(\cM,\tau)$ by explicitly defining an involutory permutation $s_3$ of $\cF$ that plays the role of the fourth generator of the connection group of the extension $(\cM,\tau)$. This permutation is defined by its action on the set of white flags $W$. Note that any white flag is of the form $\Phi \sigma$ for some $\sigma \in \aut^+(\cM)$. With this notation, for any  $\Phi \sigma \in W$ we let $(\Phi \sigma)^{s_3} = \Phi^{r_0}\tau\sigma$. For a black flag, which must be of the form $ \Phi^{r_0}\tau\sigma$ for some $\sigma \in \aut^+(\cM)$, we let $(\Phi^{r_0}\tau\sigma)^{s_3}= \Phi \sigma$, so that $s_3$ has order $2$. Note that $s_3$ is a permutation of $\cF$ but, in principle, it need not  be an element of $\mon(\cM)$. However, \cite[Theorem 3.1]{PellicerWilson_2021_RotaryOneFacet} guarantees that $s_3$ is a well-defined permutation of $\cF$ such that $(\cM,\tau):= (\cF;r_0,r_1,r_2,s_3)$ is a well-defined rotary $4$-maniplex. Moreover \cite[Theorem 3.1]{PellicerWilson_2021_RotaryOneFacet} also states that if in addition $\tau$ commutes with $\rho_0$, then $(\cM,\tau)$ is reflexible. Let us show that the converse of this is also true.
 
\begin{proposition}
Let $\cM$ be an orientable regular map and let $\tau \in \aut^+(\cM)$ be an involutory automorphism of $\cM$ such that $(\tau\s_1)^2=1$.
Then $(\cM,\tau)$ is an orientable rotary one-facet $4$-maniplex. Moreover, $(\cM,\tau)$ is regular if and only if $\tau\rho_0$ has order $2$.
\end{proposition}

\begin{proof}
In light of \cite[Theorem 3.1]{PellicerWilson_2021_RotaryOneFacet}, we only need to show that if $\tau \rho_0$ has order greater than $2$, then $(M, \tau)$ is chiral. We will do so by exhibiting a non-involutory twister $w$ and showing that $(\cM, \tau)$ is isomorphic to the chiral maniplex $\cM[w]$.

Let $\Phi$ be the base flag of $\cM$. Since $\cM$ is regular, there is a unique $w \in \mon(\cM)$ such that $\Phi^w = \Phi^{r_0}\tau$. We claim that $w$ is a twister with order equal to that of $\tau \rho_0$. First, consider the following computation:
\begin{align*}
  (\Phi^w)^w = (\Phi^{r_0}\tau)^w = (\Phi \rho_0\tau)^w = (\Phi^w)\rho_0\tau = (\Phi^{r_0}\tau) {\rho_0\tau} =  \Phi{\rho_0\tau\rho_0\tau}.
\end{align*}
where the second and fifth equalities follow from the fact $\Phi$ is the base flag (and thus $\Phi^{r_0} = \Phi{\rho_0}$), and the third one holds because $w \in \mon(\cM)$ and commutes with all elements of $\aut(\cM)$. In fact, it is easy to see from here that $w^k$ fixes $\Phi$ if and only if $(\rho_0 \tau)^k$ does, and it follows that the order of $w$ is equal to the order of $\tau \rho_0$ (recalling that $\tau$ is an involution). Thus $w$ is non-involutory.

Next, we need to show that $w \neq r_i$ for $i \in \{0, \ldots, n-1\}$. If $w = r_i$, then by the definition of $w$ we have
\[ \Phi^i = \Phi^0 \tau = (\Phi \tau)^0, \]
so that $\Phi \tau = \Phi^{i,0}$. But then
\[ \Phi \tau \rho_0 = \Phi^{i,0} \rho_0 = (\Phi \rho_0)^{i,0} = \Phi^{0,i,0}. \]
Then we would have $\Phi (\tau \rho_0)^2 = \Phi$, contradicting that $\tau \rho_0$ has order greater than 2. So $w \neq r_i$. 

Now, we need to show that $r_iwr_i = w^{-1}$ for $i \in \{0,1\}$. Recall that if $\Psi \in W$, then $\Psi^w = \Psi^{s_3}$ (where $s_3$ is the last generator of $\mon(\cM, \tau))$. Moreover, $ \Psi^{s_3r_is_3r_i} = \Psi$ for all $\Psi \in \cF$ by \cite[Theorem 3.1]{PellicerWilson_2021_RotaryOneFacet}. Then, for $i \in \{0,1\}$ and the base flag $\Phi$, we have
\begin{align*}
    \Phi^{wr_iwr_i}=\Phi^{s_3r_iwr_i}=(\Phi^{s_3r_i})^{wr_i} = (\Phi^{s_3r_i})^{s_3r_i} = \Phi^{s_3r_is_3r_i} = \Phi.
\end{align*}
It follows that $\Phi^w = \Phi^{r_iw^{-1}r_i}$, and since $\cM$ is regular, we have $w = r_iw^{-1}r_i$.

To see that $w$ is a twister, it remains to show that it reverses orientation. This is easily seen from the regularity of $\cM$ and the fact that $r_0\tau$ reverses orientation. Therefore, $w$ is indeed a twister.

Now, if we let $r_3$ be defined as in \Cref{eq:rn}, then clearly $r_3 = s_3$ and we have $\cM[w] = (\cM,\tau)$. In particular, $(\cM,\tau)$ is chiral.      
\end{proof}

\section{Open problems and future directions}
\label{sec:problems}

Several open problems follow naturally from our investigations here. 

\begin{problem}
Characterize the unfaithful $2$-orbit $4$-maniplexes (other than the chiral ones).
\end{problem}

\begin{problem}
Characterize orientable regular maps that do not admit a one-facet regular extension (such as the map described in \cref{ex:MK}).
\end{problem}

\begin{problem}
Characterize orientable regular maps that admit a one-facet chiral extension.
\end{problem}

One more problem seems likely to be difficult, but would be of great use to the community.

\begin{problem}
For each $n$, describe a one-facet chiral $n$-maniplex with regular facets, ideally where the facets form an obvious family. 
\end{problem}

In a future paper (see \cite{r4m-census}), the authors will describe how they produced the data on rotary 4-maniplexes \cite{maniplex-data} and will investigate the relative frequency of the different ways that a rotary 4-maniplex can be unfaithful.

\section{Acknowledgments}
This research project was supported by the Slovenian Research and Innovation Agency (ARIS), research projects,  P1-0294, J1-4351, N1-0462 and the bilateral activity BI-US/24-26-025.
 
\newpage
\printbibliography
\end{document}